\documentclass[12 pt]{article}
\usepackage{graphicx} 
\usepackage{graphicx}
\usepackage{amsmath,amsthm,amssymb,enumerate}
\usepackage{euscript,mathrsfs}
\usepackage{color}
\usepackage{dsfont}
\usepackage{color}
\usepackage{xcolor}
\usepackage[framemethod=tikz]{mdframed}
\allowdisplaybreaks

\newcommand{\an}[1]{{\color{black} #1}}

\usepackage{soul}
\usepackage{esint}
\catcode`\@=11 \@addtoreset{equation}{section}

\catcode`\@=12

\allowdisplaybreaks

\newtheorem{Theorem}{Theorem}[section]
\newtheorem{Proposition}[Theorem]{Proposition}
\newtheorem{Lemma}[Theorem]{Lemma}
\newtheorem{Corollary}[Theorem]{Corollary}

\theoremstyle{definition}
\newtheorem{Definition}[Theorem]{Definition}

\newtheorem{Remark}[Theorem]{Remark}

\newcommand{\bTheorem}[1]{
\begin{Theorem} \label{T#1} }
\newcommand{\eT}{\end{Theorem}}

\newcommand{\bProposition}[1]{
\begin{Proposition} \label{P#1}}
\newcommand{\eP}{\end{Proposition}}

\newcommand{\bLemma}[1]{
\begin{Lemma} \label{L#1} }
\newcommand{\eL}{\end{Lemma}}

\newcommand{\bCorollary}[1]{
\begin{Corollary} \label{C#1} }
\newcommand{\eC}{\end{Corollary}}

\newcommand{\bRemark}[1]{
\begin{Remark} \label{R#1} }
\newcommand{\eR}{\end{Remark}}

\newcommand{\bDefinition}[1]{
\begin{Definition} \label{D#1} }
\newcommand{\eD}{\end{Definition}}

\newcommand{\Del}{\Delta_x}

\newcommand{\Ds}{\mathbb{D}_x}

\newcommand{\tvm}{\widetilde{\vc{m}}}

\newcommand{\bfphi}{\boldsymbol{\varphi}}

\newcommand{\bFormula}[1]{
\begin{equation} \label{#1}}
\newcommand{\eF}{\end{equation}}

\newcommand{\Ov}[1]{\overline{#1}}

\newcommand{\aleq}{\lesssim} 

\newcommand{\ageq}{\stackrel{>}{\sim}}

\newcommand{\vr}{\varrho}
\newcommand{\vre}{\vr_\ep}

\newcommand{\vue}{\vu_\ep}
\newcommand{\tvr}{\tilde \vr}
\newcommand{\tvu}{{\tilde \vu}}

\newcommand{\vt}{\vartheta}
\newcommand{\vu}{\vc{u}}
\newcommand{\vm}{\vc{m}}

\newcommand{\vc}[1]{{\bf #1}}

\newcommand{\Div}{{\rm div}_x}
\newcommand{\Grad}{\nabla_x}

\newcommand{\dx}{\,{\rm d} {x}}

\newcommand{\dt}{\,{\rm d} t }

\newcommand{\dxdt}{\dx  \dt}
\newcommand{\intO}[1]{\int_{\Omega} #1 \ \dx}
\newcommand{\avintO}[1]{\fint_{\Omega} #1 \dx}

\newcommand{\D}{{\rm d}}

\newcommand{\ep}{\varepsilon}

\newcommand{\br}{ \nonumber \\ }

\def\softd{{\leavevmode\setbox1=\hbox{d}%
          \hbox to 1.05\wd1{d\kern-0.4ex{\char039}\hss}}}
\definecolor{Cgrey}{rgb}{0.85,0.85,0.85}
\definecolor{Cblue}{rgb}{0.50,0.85,0.85}
\definecolor{Cred}{rgb}{1,0,0}
\definecolor{fancy}{rgb}{0.10,0.85,0.10}

\newcommand\Cbox[2]{%
    \newbox\contentbox%
    \newbox\bkgdbox%
    \setbox\contentbox\hbox to \hsize{%
        \vtop{
            \kern\columnsep
            \hbox to \hsize{%
                \kern\columnsep%
                \advance\hsize by -2\columnsep%
                \setlength{\textwidth}{\hsize}%
                \vbox{
                    \parskip=\baselineskip
                    \parindent=0bp
                    #2
                }%
                \kern\columnsep%
            }%
            \kern\columnsep%
        }%
    }%
    \setbox\bkgdbox\vbox{
        \color{#1}
        \hrule width  \wd\contentbox %
               height \ht\contentbox %
               depth  \dp\contentbox
        \color{black}
    }%
    \wd\bkgdbox=0bp%
    \vbox{\hbox to \hsize{\box\bkgdbox\box\contentbox}}%
    \vskip\baselineskip%
}

\mdfdefinestyle{MyFrame}{%
	linecolor=black,
	outerlinewidth=1pt,
	roundcorner=5pt,
	innertopmargin=\baselineskip,
	innerbottommargin=\baselineskip,
	innerrightmargin=10pt,
	innerleftmargin=10pt,
	backgroundcolor=white!20!white}

\date{}

\begin{document}


\title{\bf On the exponential decay to an equilibrium for non-Newtonian compressible fluids}

\author{Anna Abbatiello\footnote{\texttt{anna.abbatiello@unicampania.it}} 
\and Eduard Feireisl\footnote{\texttt{feireisl@math.cas.cz}}}

\date{}

\maketitle

\medskip

\centerline{University of Campania ``L.~Vanvitelli", Department of Mathematics and Physics}

\centerline{Viale A.~Lincoln 5, 81100 Caserta, Italy}

\medskip

\centerline{Institute of Mathematics of the Academy of Sciences of the Czech Republic,}

\centerline{\v Zitn\' a 25, CZ-115 67 Praha 1, Czech Republic}

\maketitle

\begin{abstract}
	
We consider a simple model of a compressible non-Newtonian viscous fluid, where 
the viscous stress is identified with a subdifferential of a convex functional. We show that for arbitrary finite energy initial data, the problem admits a generalized dissipative solution that stabilizes to an equilibrium for 
large times at an exponential rate. In particular, any weak solution of the problem enjoys the same property as long as it exists globally in time.

\end{abstract}

\bigskip


\bigskip

\section{Introduction}

One of the simplest models of the motion of a \emph{compressible non--Newtonian viscous fluid} can be written in the form 
\begin{align}
\partial_t \vr + \Div (\vr \vu) &= 0, \label{i1} \\
\partial_t (\vr \vu) + \Div (\vr \vu \otimes \vu) + \Grad p &= \Div \mathbb{S},	
\label{i2}
\end{align}	 
where $\vr = \vr(t,x)$ is the fluid mass density, 
$\vu = \vu(t,x)$ the velocity, $p = p(\vr)$ the pressure, and 
$\mathbb{S}$ the viscous stress related to the symmetric gradient 
of the velocity
\[
\Ds \vu = \frac{ \Grad \vu + \Grad^t \vu }{2}
\]	
as 
\begin{equation} \label{i3}
\mathbb{S} \in \partial F(\Ds \vu), 
\end{equation}
where $F$ is a convex potential. For the sake of simplicity, we suppose the 
fluid is confined to a bounded spatial domain $\Omega \subset R^d$, $d=2,3$, on the boundary of which we impose the conventional \emph{no--slip} boundary conditions 
\begin{equation} \label{i4}
	\vu|_{\partial \Omega} = 0.
\end{equation}	

If 
\begin{equation} \label{i5} 
	0 \in \partial F(0), 
\end{equation}
the problem admits a static \emph{equilibrium solution} 
\begin{equation} \label{i6} 
\vr_s = \Ov{\vr} ,\ \mbox{where}\ 
\Ov{\vr} = \avintO{\vr(t, \cdot)},\ \vu_s = 0.	
\end{equation}

Our goal is to identify the class of solutions $(\vr, \vu)$ of problem 
\eqref{i1}--\eqref{i4} decaying \emph{exponentially} to the equilibrium 
$(\Ov{\vr}, 0)$, specifically, 
\begin{equation} \label{i7} 
\| \vr(t, \cdot) - \Ov{\vr} \|_{L^1(\Omega)} + 
\intO{ \vr |\vu|^2 (t, \cdot) } \leq C \exp(-\delta t),\ \delta > 0, 
\end{equation}
where the constant $C$ may depend on the norm of the initial data.

\subsection{Global--in--time solutions}

In view of the recent results concerning the blow--up of solutions 
of the barotropic Navier--Stokes system, see e.g. Merle et al. 
\cite{MeRaRoSz}, \cite{MeRaRoSzbis}, Buckmaster et al. \cite{BUCLGS}, 
Cao-Labora et al \cite{CLGSShiSta}, the existence of global in time 
\emph{regular} solutions of problem \eqref{i1}--\eqref{i4} even for smooth initial data is ruled out. If the problem is linear in $\Ds \vu$, there are weak solutions introduced in the seminal work of Lions \cite{LI4} (see also the extension of the theory in \cite{EF70}). For a \emph{non--linear} constitutive 
relation \eqref{i3}, only a few results concerning the existence of global--in--time weak solutions are available, see Mamontov \cite{MAM1}, 
\cite{MAM2}.

In \cite{AbbFeiNov}, we proposed a new concept of \emph{dissipative solution} 
to problem \eqref{i1}--\eqref{i4} that accommodates possible large oscillations/concentrations that may occur in the families of weak solutions to problem \eqref{i1}--\eqref{i4}. In \cite{FeiKwoNov}, several results have been obtained concerning the long--time behaviour of the dissipative solutions. In particular, a class of dissipative solutions has been identified, for which 
\[
\| \vr(t, \cdot) - \Ov{\vr} \|_{L^1(\Omega)} + 
\intO{ \vr |\vu|^2 (t, \cdot) } \to 0 \ \mbox{as}\ t \to \infty.
\]

In this paper, we go beyond the results of \cite{FeiKwoNov} and show 
there are dissipative solutions exhibiting the \emph{exponential decay} to equilibrium 
\eqref{i7} for any finite energy initial data. Moreover, we relax considerably 
some technical restrictions imposed in \cite{FeiKwoNov}.

\begin{Definition}[\bf Dissipative solutions] \label{iD1}

We say that $(\vr, \vu)$ is \emph{dissipative solution} of problem \eqref{i1}--\eqref{i4} in $[0, \infty) \times \Omega$ emanating from the initial data 
\begin{align}
\vr(0, \cdot) &= \vr_0,\ \vr \vu (0, \cdot) = \vm_0, \br	 
\vr_0 &\in L^\gamma(\Omega),\ \vr_0 \geq 0, \ 
\vm_0 \in L^{\frac{2 \gamma}{\gamma + 1}}(\Omega; R^d),\ 
\frac{ |\vm_0 |^2 }{\vr_0} \in L^1(\Omega), \ \mbox{for some}\ \gamma > 1, 
\label{i8} 
\end{align}
if the following holds:
\begin{itemize}
\item 
\[
\vr \in C_{\rm weak}([0, \infty); L^\gamma(\Omega)),\ \vr \geq 0,\  
\vm = \vr \vu \in C_{\rm weak}([0, \infty); L^{\frac{2 \gamma}{\gamma + 1}}(\Omega; R^d)), 
\]
and the integral identity
\begin{equation} \label{i9}
	\int_0^\infty \intO{ \Big[ \vr \partial_t \varphi + \vr \vu \cdot \Grad 
		\varphi \Big] } \dt = - \intO{\vr_0 \varphi (0, \cdot) }
\end{equation}
is satisfied for any $\varphi \in C^1_c([0, \infty) \times \Ov{\Omega})$.

\item There exists a tensor valued function (viscous stress) 
\[
\mathbb{S} \in L^1_{\rm loc}([0,T) \times \Ov{\Omega}; R^{d \times d}_{\rm sym}) 
\]	
such that 
\begin{equation} \label{i10}
\int_0^T \intO{ \Big[ F(\Ds \vu) + F^*(\mathbb{S}) \Big] } \dt < \infty 
\ \mbox{for any finite}\ T > 0,\ \vu|_{\partial \Omega} = 0 
\ \mbox{in the sense of traces,}
\end{equation}	
and the integral identity
\begin{align}
\int_0^\infty &\intO{ \Big[ \vr \vu \cdot \partial_t \bfphi + 
	\vr \vu \otimes \vu : \Grad \bfphi + p(\vr) \Div \bfphi \Big] } \dt \br
&= \int_0^\infty \intO{ \Big[ \mathbb{S}: \Grad \bfphi }   - 
\int_{\Ov{\Omega}} \Grad \bfphi : \D \mathfrak{R}(t) \Big] \dt - 
\intO{ \vm_0 \cdot \bfphi (0, \cdot) }  
\label{i11}	
\end{align}	
for any $\bfphi \in C^1_c([0, \infty) \times \Ov{\Omega})$, $\bfphi|_{\partial \Omega} = 0$, where 
\begin{equation} \label{i12}
\mathfrak{R} \in L^\infty_{\rm weak - (*)}(0 , \infty;\mathcal{M}^+(\Ov{\Omega}; R^{d \times d}_{\rm sym}))
\end{equation}	
denotes the so-called Reynolds stress.

\item The energy inequality 
\begin{align}
&- \int_0^\infty \partial_t \psi \left( \intO{ \left[ \frac{1}{2} \vr |\vu|^2 + P(\vr) \right]} + 
\int_{\Ov{\Omega}} \D \mathfrak{E} \right) \dt \br
&\quad + \int_0^\tau \psi \intO{ \Big[ F(\Ds \vu) + F^*(\mathbb{S}) \Big] } \dt 
\leq \psi(0) \intO{  \left[ \frac{1}{2} \frac{|\vm_0|^2}{\vr_0} + P(\vr_0) \right] } 
\label{i13}
\end{align}	
holds for any $\psi \in C^1_c([0, \infty)$, $\psi \geq 0$, where $P$, 
\[
P'(\vr) \vr - P(\vr) = p(\vr), 
\]
is the pressure potential, and 
\[
\mathfrak{E} \in L^\infty_{{\rm weak-(*)}}(0, \infty; \mathcal{M}^+(\Ov{\Omega}))
\]
\an{is} the energy defect related to $\mathfrak{R}$ through a compatibility 
condition 
\begin{equation} \label{i14}
\underline{d} \mathfrak{E} \leq {\rm trace}[\mathfrak{R}] \leq \mathfrak{E}
\Ov{d}
\end{equation} 
for certain positive constants $0 <\underline{d} \leq \Ov{d}$ depending only on the structural properties of $p$ and $F$.	

\end{itemize}		
\end{Definition}

\noindent We refer the reader to \cite{AbbFeiNov} for the existence and basic properties of dissipative solutions, see also 
\cite[Section 2.1]{FeiKwoNov} concerning the validity of the energy inequality in the differential form.
In particular, the dissipative solutions enjoy the weak--strong uniqueness property, meaning they coincide with the strong solutions of the 
same problem, in particular $\mathfrak{C} \equiv 0$, as long as the strong solution exists. 	

For the sake of simplicity, we focus on the standard example of $q-$growth 
non-degenerate viscous stress 
\begin{equation}
\mathbb{S} = \mathbb{S}(\Ds \vu) = 	
\mu_0 \left( \mu_1 + \left| \Ds \vu - \frac{1}{d} {\rm tr}[ \Ds \vu] \right|^2 
\right)^{\frac{q - 2}{2}}  \left( \Ds \vu - \frac{1}{d} {\rm tr}[ \Ds \vu] \right),\ \mu_0 > 0,\ \mu_1 > 0,\ q > 1,
\label{i15}
\end{equation}	 
with the associated convex potential 
\begin{equation}
F( \Ds \vu) = \frac{\mu_0}{q} \left( \mu_1 + \left| \Ds \vu - \frac{1}{d} {\rm tr}[ \Ds \vu] \right|^2 
\right)^{\frac{q}{2}} - \frac{\mu_0}{q} \mu^{\frac{q}{2}}_1. 
\label{i16}
\end{equation}	
In particular, the Newtonian fluid corresponds to $q = 2$. Note that 
$F$ is normalized so that $F(0) = 0$. The tensor $\mathbb{S}$ represents the so-called shear viscosity. The bulk viscosity in models of compressible fluids 
\an{is} represented by a diagonal matrix proportional to $\Div \vu$. The dissipative 
effect of the bulk viscosity is not essential for our results so we have omitted it for the sake of simplicity. It will become clear from the proofs that bulk viscosity can be always included as it provides extra estimates enhancing the decay rate.

Again for simplicity, we consider the ``isentropic'' pressure 
\begin{equation}
p(\vr) = a \vr^{\gamma},\ a > 1,\ \gamma > 1,
\ P(\vr) = \frac{a}{\gamma - 1} \vr^\gamma. 
\label{i17}
\end{equation}	
In this very particular case, 
the existence of global--in--time dissipative solutions in the sense of 
Definition \ref{iD1} was shown in \cite[Theorem 3.8]{AbbFeiNov}.

Before stating our main result, let us recall the Sobolev embedding theorem 
\begin{align}
	W^{1,q} (\Omega; R^d) &\hookrightarrow L^{q^*}(\Omega; R^d),
	\br q^* &= \frac{dq}{d - q} \ \mbox{if}\ q < d,\ 
	q^* \ \mbox{arbitrary finite if}\ q = d ,\ q^* = \infty \ \mbox{if}\ q > d,  
	\label{D5}
\end{align}
where the last embedding is in fact to the space of H\" older continuous functions.

Our goal is to show the following result 
\begin{Theorem}[\bf Exponential stabilization] \label{iT1}
Let $\Omega \subset R^d$, $d=2,3$ be a bounded Lipschitz domain. Suppose 
the initial data are as in \eqref{i8}, and 
\[
\Ov{\vr} = \avintO{\vr_0 } > 0.
\]
Let $F$ and $p$ be given by 
\eqref{i16}, \eqref{i17}, respectively, where 
\begin{align} 
\frac{1}{\gamma} + \frac{2}{q^*} &< 1,
\label{i19} \\
\gamma &> \min \left\{ q - 1; \frac{q}{q - 1} \right\} \label{i18}\an{.}
\end{align}

Then there exist a constant $\delta > 0$ and a dissipative solution 
$(\vr, \vu)$ emanating from the initial data $(\vr_0, \vm_0)$ satisfying 
\begin{equation} \label{i20}
\| \vr(t, \cdot) - \Ov{\vr} \|_{L^\gamma(\Omega)} + 
 \intO{ \vr |\vu|^2 (t, \cdot)} \leq C \exp(- \delta t),	
\end{equation}
where $C$ depends on the amplitude of the initial data, the domain $\Omega$, and the structural constants $\mu_0$, $\mu_1$, $a$, $q$, and $\gamma$.
\end{Theorem}	

\begin{Remark} \label{iR2}
As we shall show below, hypothesis \eqref{i18} guarantees the validity of the renormalized version of the equation of continuity. Hypothesis \eqref{i19} 
is needed for the integrability of the convective term $\vr \vu \otimes \vu$.
In particular, it follows that 
\begin{equation} \label{i200}
\gamma > 1,\ q^* > 2 \ \Rightarrow \ q > 1 \ \mbox{if}\ d = 2,\ 
q > \frac{6}{5} \ \mbox{if}\ d =3.
\end{equation}
Moreover, \eqref{i19} is always satisfied as soon as $q \leq 2$.
\end{Remark}	

Motivated by the apparent analogy with the theory of turbulence, we call the 
quantity
\begin{equation} 
\mathcal{E} = \intO{ \left[ \frac{1}{2} \frac{ |\vm|^2 }{\vr} + P(\vr) \right] (t,\cdot)}
+ \int_{\Ov{\Omega}} \D \mathfrak{E}(t) 
\label{i21}
\end{equation}	
the (total) \emph{energy} of the system, while 
\[
t \mapsto \intO{ \left[ \frac{1}{2} \frac{|\vm|^2}{\vr} + P(\vr) \right](t, \cdot) }
\]
is called \emph{mean flow energy}. Here the kinetic energy is interpreted as
\[
\frac{1}{2} \frac{|\vm|^2}{\vr} = \left\{ \begin{array}{l} \frac{1}{2} \frac{|\vm|^2}{\vr} \ \mbox{if}\ \vr > 0, \\ 
	0 \ \mbox{if}\ \vr = 0, \vm =0 ,  \\ 
	\infty \ \mbox{otherwise},          \end{array} \right. 
\] 
- a convex l.s.c. function for $(\vr, \vm) \in R^{d+1}$.
Following 
DiPerna \cite{DiP2}, we introduce a partial ordering between two 
dissipative solutions with the associated total energies, 
\begin{align}
	(\vr^1, \vu^1, \mathcal{E}^1) &\prec_{DiP} (\vr^2, \vu^2, \mathcal{E}^2) \br
	\qquad &\Leftrightarrow_{\rm def}  \qquad \br 
	{ \mathcal{E}^1 (t+) } &\leq { \mathcal{E}^2 (t+) } \ \mbox{for all}\ t \in (0,\infty). 
	\nonumber
\end{align}	
Note that, in accordance with the energy inequality \eqref{i13}, 
$\mathcal{E}$ can be identified with a non--increasing function of the time $t$ 
admitting the one-sided limits $\mathcal{E}(t \pm)$ for any $t > 0$.
We say a dissipative solution is \emph{minimal}, if it is minimal 
with respect to the partial ordering $\prec_{DiP}$ in the class of all dissipative solutions emanating from the same initial data. As proved in 
\cite[Theorem 5.1]{FeiKwoNov}, minimal solutions in the 
class of all dissipative solutions with vanishing traceless part of the 
Reynolds stress, 
\[
\mathfrak{R} - \frac{1}{d}{\rm tr} [ \mathfrak{R}] = 0, 
\]
converge to the equilibrium $[\Ov{\vr}, 0]$ with an unspecified rate, 
\begin{equation} 
\| \vr(t, \cdot) - \Ov{\vr} \|_{L^\gamma(\Omega)} + 
\frac{1}{2} \intO{ \vr |\vu|^2 (t, \cdot)}  \to 0 \ \mbox{as}\ t \to \infty.	
\label{i22}
\end{equation}	

Theorem \ref{iT1} above provides the exponential decay in \eqref{i22}, which, however, may not be valid for \emph{any} minimal solution. It is also worth noting that the original hypothesis 
\[
\frac{1}{\gamma} + \frac{1}{q} \leq 1
\]
imposed in \cite{FeiKwoNov} has been replaced by much less restrictive stipulation \eqref{i18}.
 
Unconditional convergence holds in the class of \emph{weak} solutions for which $\mathfrak{E} = 0$ and therefore $\mathfrak{R} = 0$. 

\begin{Theorem}[\bf Exponential stabilization for weak solutions] \label{iT2}
Under the hypotheses of Theorem \ref{iT1}, suppose the problem admits 
a weak solution, meaning a dissipative solution with $\mathfrak{E} \equiv 0$. 

Then the conclusion of Theorem \ref{iT1} holds, specifically, 
\[
	\| \vr(t, \cdot) - \Ov{\vr} \|_{L^\gamma(\Omega)} + 
	\frac{1}{2} \intO{ \vr |\vu|^2 (t, \cdot)} \leq C \exp(- \delta t),\ \delta > 0.
\]	

\end{Theorem}	

Note that the \emph{global existence} of weak solutions is known only in the linear Newtonian case $q = 2$, see Lions \cite{LI4} and \cite{EF70}. In this context, Theorem \ref{iT2} was proved by Peng, Shi, and Wu \cite{PengShiWu}. 
The existence of global weak solutions for the multidimensional truly non-Newtonian case 
is available only for the linear pressure $p(\vr) = a \vr$ ($\gamma = 1$), 
see Basari{\'c} \cite{Basa2022}, Mamontov \cite{MAM1}, \cite{MAM2}.

Our approach is based on a careful analysis of available pressure estimates 
in the spirit of the linear barotropic Navier--Stokes system. To this end, 
we show there are dissipative solutions satisfying the renormalized equation 
of continuity in the sense of DiPerna and Lions \cite{DL}. This is a result of independent interest, in particular in the case 
\[
\min \left\{ q - 1; \frac{q}{q - 1} \right\} = q-1, \ \mbox{meaning}\ 
1 < q < \frac{ 3 + \sqrt{5}}{2}, 
\]
where the standard theory \cite{DL} does not apply. Similarly to the Navier--Stokes system, the proof is based on boundedness of the oscillation defect measure, see \cite{EF70}. Note, however, that this argument is far from being straightforward in the class of dissipative solutions, where the estimates 
are hampered by the {\it a priori} unknown Reynolds stress tensor $\mathfrak{R}$. 

The crucial observation, inspired by a similar result proved in \cite[Theorem 3.1]{FeiJuLu}, is the existence of global--in--time dissipative solutions with 
an arbitrarily small energy defect $\mathfrak{E}$, 
see Proposition \ref{sP1} and Corollary \ref{eC1}. It is worth noting that 
the proof is based on Zorn's Lemma equivalent to Axiom of Choice. 

Combining the uniform bounds with the existence of a dissipative solution with \an{an} arbitrarily small defect, we deduce the exponential decay of the latter claimed in Theorem \ref{iT1}.

The paper is organized as follows. In Section \ref{p}, we recall the concept of renormalized solution of the equation of continuity, together with some basic facts concerning the dissipative solutions. In Section \ref{s},  we recall the existence of dissipative solutions with a diagonal Reynolds stress. Section 
\ref{e} is central to the paper. We show that the problem admits dissipative solutions with an arbitrarily small Reynolds stress for any finite energy initial data. In Section \ref{pr}, we deduce the pressure estimates necessary for the analysis of the decay properties. In Section \ref{r}, we show, 
under the hypotheses of Theorem \ref{iT1}, there exists a dissipative solution satisfying the equation of continuity in the {renormalized} sense of DiPerna and Lions \cite{DL}. In Section \ref{D}, we complete the proof of the main result. 
Final comments and possible extensions are discussed in Section \ref{C}.

\section{Preliminaries} 
\label{p}

In this section, we collect the known results concerning the dissipative solutions relevant to the proof of exponential {stabilization.}

\subsection{Renormalized equation of continuity}

The density $\vr$ and the velocity $\vu$ represent a \emph{renormalized solution} of 
the equation of continuity \eqref{i1} if the integral identity 
\begin{equation} 
\int_0^\infty \intO{ \left[ 
b(\vr) \partial_t \varphi + b(\vr) \vu \cdot \Grad \varphi + 
\Big( b(\vr) - b'(\vr) \vr \Big) \Div \vu \right] } = - \intO{ b(\vr_0) 
\varphi (0, \cdot) }
\label{p1}
\end{equation}	
holds for any $\varphi \in C^1_c([0, \infty) \times \Ov{\Omega})$, and any 
$b \in C^1[0, \infty), \ b' \in C^1_c[0, \infty)$. It follows from the nowadays standard DiPerna--Lions theory \cite{DL}, that any weak solution of the 
equation of continuity \eqref{i9} is a renormalized solution as soon as 
\[
\frac{1}{\gamma} + \frac{1}{q} \leq 1.  
\]
In particular, this condition follows from hypothesis \eqref{i18} whenever 
\[
\min \left\{ q - 1; \frac{q}{q - 1} \right\} = \frac{q}{q-1}\ 
\mbox{meaning} \ q \geq \frac{3 + \sqrt{5}}{2}. 
\]
In the opposite case, the proof is more delicate and will be carried out below.

The next result was proved in \cite[Proposition 2.2]{FanFeiHof}. 

\begin{Lemma} [\bf Strong continuity of renormalized solutions] \label{pL1}
Let 
\begin{align}
\vr &\in C_{\rm weak}([0, \infty), L^\gamma(\Omega)),\ 
\vu \in L^q_{\rm loc}([0, \infty); W^{1,q}_0(\Omega; R^d)),\br 
\frac{1}{\gamma} &+ \frac{1}{q^*} < 1.
\label{con}
\end{align}
solve the renormalized equation \eqref{p1}. 

Then
\[
\vr \in C([0, \infty); L^1(\Omega)).
\] 

\end{Lemma}

Note that \eqref{con} follows immediately from \eqref{i19}.

\subsection{Concatenation of dissipative solutions}

The following concatenation property follows easily from the 
weak continuity of $\vr$ and $\vm$, and the weak lower semi-continuity of the total energy. 

\begin{Lemma}[\bf Concatenation property] \label{pL2}
	
Let $(\vr^1, \vu^1)$, together with $(\mathfrak{R}^1, \mathfrak{E}^1)$ be a dissipative solution in $[0, \infty) \times \Omega$ emanating from the initial data $(\vr_0, \vm_0)$. Let $(\vr^2, \vu^2)$, together with $(\mathfrak{R}^2, \mathfrak{E}^2)$ be a dissipative solution in $[0, \infty) \times \Omega$ emanating from the initial data $(\vr^1(T, \cdot), \vm^1 = 
\vr^1 \vu^1 (T, \cdot))$.

Then the following holds:

\begin{itemize} 
\item The couple $(\vr, \vu)$ defined as 
\[
(\vr, \vu)(t, \cdot) = \left\{ \begin{array}{l} (\vr^1(t, \cdot), \vu^1(t, \cdot))\ \mbox{for}\  t \in [0, T) \times \Omega \\ 
\vr^2(t - T, \cdot), \vu^2(t - T, \cdot)\ \mbox{for} \ t \in [T; \infty)    \end{array} \right. 
\]
is a dissipative solution in $[0, \infty) \times \Omega$ emanating from the initial data $(\vr_0, \vm_0)$, and with 
\[
\mathfrak{R}|_{(0,T)} = \mathfrak{R}^1, \ \mathfrak{R}|_{(T, \infty)} = \mathfrak{R}^2(t-T, \cdot),\ \mathfrak{E}|_{(0,T)} = \mathfrak{E}^1, \ \mathfrak{E}|_{(T, \infty)} = \mathfrak{E}^2(t-T, \cdot). 
\]

\item 
If $\mathcal{E}^i$, $i=1,2$ is the total energy associated to 
$(\vr^i, \vu^i)$, $i =1,2$, respectively, then 
\[
\mathcal{E}(t, \cdot) = \left\{ \begin{array}{l} \mathcal{E}^1(t) \ \mbox{for}\   t \in [0, T) \\ 
	\mathcal{E}(t) = \mathcal{E}^2(t - T)\ \mbox{for} \ t \in [T; \infty)    \end{array} \right. 
\]
represents a total energy for $(\vr, \vu)$.

\item If, moreover, both $(\vr^1, \vu^1)$ and $(\vr^2, \vu^2)$ are renormalized solutions of the equation of continuity, then so is $(\vr, \vu)$.

\end{itemize}

\end{Lemma}

\noindent Note carefully that concatenation of two renormalized solutions is possible due to the strong continuity of the densities stated in Lemma \ref{pL1}.

\section{Solutions with diagonal Reynolds stress}
\label{s}

Our aim is to show that under the hypotheses of Theorem \ref{iT1}, the problem 
admits global in time dissipative solutions with vanishing non--diagonal part of the Reynolds stress. Indeed this has been already observed in \cite[Remark 4.1]{FeiKwoNov}. The reason is that the non--diagonal part of $\mathfrak{R}$ in the construction 
of dissipative solution is generated by possible oscillation/concentration defect in the convective term $\vr \vu \otimes \vu$. These are however ruled 
out by  hypothesis \eqref{i19}. Thus the only contribution 
to the Reynolds stress comes from the pressure $p(\vr)$ due to the lack of compactness of the density. Obviously, this problem does not occur if either

\medskip 
\noindent
$\bullet$ the pressure is linear $p(\vr) = a \vr$, $\gamma = 1$,  see 
Basari{\'c} \cite{Basa2022}, Mamontov \cite{MAM1}, \cite{MAM2}; 

\noindent
or

\medskip
\noindent
$\bullet$ the viscous stress is linear $q = 2$, and the desired compactness of the density is obtained by the method developed in \cite{LI4} and \cite{EF70}.

Summing up the previous discussion we report the following result. 

\begin{Lemma}[\bf Solutions with diagonal defect] \label{sL1}
Under the hypotheses of Theorem \ref{iT1}, there exist dissipative solutions with vanishing traceless part of the Reynolds stress, 
\begin{equation} \label{s1}
\mathfrak{R} - \frac{1}{d} {\rm trace}[ \mathfrak{R} ] = 0.
\end{equation}
In particular, changing the notation, we may replace 
\[
\Div \mathfrak{R} \ \mbox{by}\ (\gamma - 1) \Grad \mathfrak{E} 
\]
in the momentum equation \eqref{i11}.

\end{Lemma}	

From now on, we focus on the dissipative solutions enjoying property \eqref{s1}.

\section{Solutions with small turbulent energy}
\label{e}

The results claimed in this section are absolutely crucial for the proof of stabilization to equilibrium. Motivated by \cite{FeiJuLu}, we introduce the \emph{turbulent energy}, 
\begin{equation} \label{e1}
D(t) = \mathcal{E}(t+) - \intO{ \left[ \frac{1}{2} \frac{|\vm|^2}{\vr} + P(\vr) \right] (t, \cdot) }\ \mbox{for}\ t > 0,\ D(0) = 0.
\end{equation}
Let us recall that,
in view of \eqref{i13}, the total energy $\mathcal{E}$ is non--increasing in $t$, while 
the mean flow energy 
\[
\intO{ \left[ \frac{1}{2} \frac{|\vm|^2}{\vr} + P(\vr) \right] (t, \cdot) }
\]
 is l.s.c. in view of weak continuity of $\vr$, $\vm$ in time. Consequently, the function $D$ is well defined at any  $t \in [0, \infty)$. Moreover, 
by virtue of \eqref{i13} and the weak continuity of $(\vr, \vm)$, we have 
\[
\intO{ \left[ \frac{1}{2} \frac{|\vm|^2}{\vr} + P(\vr) \right] (t, \cdot) } 
\to \intO{ \left[ \frac{1}{2} \frac{|\vm_0|^2}{\vr_0} + P(\vr_0) \right] }
\ \mbox{as}\ t \to 0+, 
\]
and, consequently, 
\[
\lim_{t \to 0+} D(t) = 0 = D(0).
\]
We conclude that $D(t)$ defined through \eqref{e1} enjoys the following properties: 
\begin{itemize}
\item $D: [0, \infty) \to [0, \infty)$ is continuous at $t = 0$,  
in particular, 
\begin{equation} \label{e2}
\lim_{t \to 0+}	D(t) = 0 = D(0); 
\end{equation}
\item 
\begin{equation} \label{e3}
D(t) = \int_{\Ov{\Omega}} \D \mathfrak{E} (t) \ \mbox{for a.a.}\ t \in (0, \infty).	
\end{equation}	
\end{itemize}	

The following crucial result may be of independent interest.

\begin{Proposition}[\bf Solutions with small turbulent energy] \label{sP1}
Given $\ep > 0$, there exists a global in time dissipative solution 
$(\vr, \vu)$ such that 
\begin{equation} 
0 \leq D(t) \leq \ep \ \mbox{for all}\ t \geq 0.
\label{e4}
\end{equation}
In particular 
\begin{equation} 
	\int_{\Ov{\Omega}} \D \mathfrak{E} (t) \leq \ep \ \mbox{for a.a.}\ t \in (0, \infty).
\label{e5}
\end{equation}	
In addition, the solution satisfies
\[
\mathfrak{R} - \frac{1}{d}{\rm trace}[\mathfrak{R}] = 0.
\]

\end{Proposition}

\begin{proof}
	
The proof follows essentially its counterpart in \cite[Theorem 3.1]{FeiJuLu}. 
Let $(\vr, \vu)$, with the associated total energy $\mathcal{E}$ be a global 
dissipative solution satisfying \eqref{s1}. We define a ``stopping time''  
\[
	T(\ep)[\vr, \vu, \mathcal{E}] = \sup \left\{ \tau \geq 0 \ \Big|\
	D (t) \leq \ep \ \mbox{for any}\ 0 \leq t < \tau \right\}.
\]
It follows from \eqref{e2} that $T(\ep) > 0$, and 
\begin{equation} \label{e6}
	D(t) \leq \ep \ \mbox{for any}\ 0 \leq t < T(\ep).	
\end{equation}

Next, we introduce the order relation
\begin{align}
	(\vr^1, \vu^1, \mathcal{E}^1) &\prec \hspace{-0.2cm} \prec (\vr^2, \vu^2, \mathcal{E}^2) \br &\Leftrightarrow_{\rm{def}} \br
	\mbox{Either}\ (\vr^1, \vu^1, \mathcal{E}^1) &= (\vr^2, \vu^2, \mathcal{E}^2),
	\br
	\mbox{or}\
	T(\ep)[\vr^1, \vu^1, \mathcal{E}^1] &< \infty,\ T(\ep)[\vr^1, \vu^1, \mathcal{E}^1]< T(\ep) [\vr^2, \vu^2, \mathcal{E}^2], \br
	\mbox{and}\ (\vr^1, \vm^1 &= \vr^1 \vu^1, \mathcal{E}^1)(t) =
	(\vr^2, \vm^2 = \vr^2 \vu^2, \mathcal{E}^2)(t)  \ \mbox{for any}\ 0 \leq t < T(\ep)[\vr^1, \vm^1, \mathcal{E}^1].
	\label{e7}
\end{align}
It is straightforward to check that the set $\mathcal{U}[\vr_0, \vm_0]$ of 
all global in time dissipative solutions starting from $(\vr_0, \vm_0)$ and satisfying 
\eqref{s1} endowed with the relation $\prec \hspace{-0.2cm} \prec$ is a partially ordered set
eligible for the application of Zorn's lemma. More precisely, Zorn's lemma is applied to the equivalent classes
\begin{eqnarray*}
	(\vr^1, \vu^1, \mathcal{E}^1 ) &\sim& (\vr^2, \vu^2, \mathcal{E}^2 ) \\
	&\Leftrightarrow_{\rm{def}}& \\
	T(\ep)[\vr^1, \vu^1, \mathcal{E}^1] &=& T(\ep)[\vr^2, \vu^2, \mathcal{E}^2] \ \mbox{and}\  
	(\vr^1, \vm^1, \mathcal{E}^1 )(t,\cdot) = (\vr^2, \vm^2, \mathcal{E}^2 )(t, \cdot)\\  \mbox{for}\  0 &\leq t \leq T(\ep) .
\end{eqnarray*}

Now, consider an ordered chain
\begin{equation}
(\vr^1, \vu^1, \mathcal{E}^1) \prec \hspace{-0.2cm} \prec
(\vr^2, \vu^2, \mathcal{E}^2) \prec \hspace{-0.2cm} \prec \dots
\prec \hspace{-0.2cm} \prec(\vr^n, \vu^n, \mathcal{E}^n),\
(\vr^i, \vu^i, \mathcal{E}^i) \in \mathcal{U}[\vr_0, \vm_0]
\ \mbox{for}\ i=1,2, \dots
\label{e8}
\end{equation}
Without loss of generality, we may assume $(\vr^i, \vu^i, \mathcal{E}^i) \ne
(\vr^j, \vu^j, \mathcal{E}^j)$ for $i \ne j$.

Our goal is to show that the chain \eqref{e8} admits an upper bound. As this is trivial if the chain is finite, we suppose it contains infinitely many items. 
If this is the case, we have 
\[
T(\ep)[\vr^n, \vu^n, \mathcal{E}^n] \nearrow T \leq \infty 
\ \mbox{as}\ n \to \infty.
\]
We define a new solution in $[0, T) \times \Omega$ by the formula
\[
(\vr, \vm, \mathcal{E}) = (\vr^n, \vm^n, \mathcal{E}^n) \ \mbox{for}\ 
0 \leq t < T(\ep)[\vr^n, \vu^n, \mathcal{E}^n] 
\]
and extend it by concatenation beyond $T$ in the case $T < \infty$. Obviously, 
$(\vr, \vm = \vr \vu, \mathcal{E})$ is the desired upper bound. 

Applying Zorn's lemma, there exists a maximal solution $(\tvr, \tvu, \widetilde{\mathcal{E}})$ in $\mathcal{U}[\vr_0, \vm_0]$. Necessarily, 
$T(\ep)[\tvr, \tvu, \widetilde{\mathcal{E}}] = \infty$, which finishes the proof. Indeed if $T = T(\ep) [\tvr, \tvu, \widetilde{E}] < \infty$, we could use Lemma \ref{pL2} and concatenate $(\tvr, \tvm, \widetilde{E})$ with another solution 
$[\vr, \vm, \mathcal{E}] \in \mathcal{U}[\tvr(T, \cdot), \tvm(T, \cdot)]$ starting from the initial data $(\tvr(T, \cdot), \tvm(T, \cdot))$. In view \an{of} the property \eqref{e2} that concatenated solution is strictly ``bigger'' 
than $(\tvr, \tvm, \widetilde{E})$ with respect to the order relation 
$\prec \hspace{-0.2cm} \prec$ in contrast with the supposed maximality of the latter.

\end{proof}	

It is obvious from the proof that one can use the same argument to obtain the existence of dissipative solutions satisfying 
\begin{equation} 
0 \leq D(t) \leq \ep(T),\ t \in [T, T+1),\ \ep(T) > 0 \ \mbox{arbitrary}. 
\label{e9}
\end{equation}	
This observation yields the following result. 

\begin{Corollary}[\bf Dissipative solutions with decreasing turbulent energy] \label{eC1}
	
Given an arbitrary function $\ep \in C[0,\infty)$, $\ep(t) > 0$ for any $t \geq  0$, 
$\ep(t) \to 0$ as $t \to \infty$, there exists a global in time dissipative solution 
$(\vr, \vu)$ such that 
\begin{equation} 
	0 \leq D(t) \leq \ep(t) \ \mbox{for all}\ t \geq 0.
	\label{e10}
\end{equation}
In particular 
\begin{equation} 
	\int_{\Ov{\Omega}} \D \mathfrak{E} (t) \leq \ep (t) \ \mbox{for a.a.}\ t \in (0, \infty).
	\label{e11}
\end{equation}	
In addition, the solution satisfies
\begin{equation} \label{e12}
\mathfrak{R} - \frac{1}{d}{\rm trace}[\mathfrak{R}] = 0.
\end{equation}

\end{Corollary}	

\begin{Remark} \label{eR1}
It is clear from the proof of Proposition \ref{sP1} that any property 
similar to \eqref{e12} is inherited by the solution selected in Corollary 
\ref{eC1} as long as solutions enjoying this property exist for arbitrary initial data. This observation becomes relevant in Section \ref{r} when we 
construct renormalized solutions. 
\end{Remark}	

\section{Pressure estimates}
\label{pr}

Pressure estimates of dissipative solutions can be derived in a similar way as their counterparts for the compressible Navier--Stokes system. First, we introduce the so--called Bogovskii operator $\mathcal{B}$ enjoying the following properties
\begin{itemize}
	\item 
	$\mathcal{B}$ is a bounded linear operator mapping $L^q_0(Q)$ to $W^{1,q}_0(Q; R^d)$, where 
	$Q$ is a bounded Lipschitz domain in $R^d$ and the symbol $L^q_0$ denotes the space of $L^q-$integrable 
	functions with zero mean:	
	\begin{align} \label{pr1}
		\Div \mathcal{B}[f] = f \ \mbox{in}\ Q \ \mbox{for any}\ f \in L^q(Q), \ \int_Q f = 0, \
		\mathcal{B}[f]|_{\partial Q} = 0, \br 
		\| \mathcal{B}[f]  \|_{W^{1,q}(Q; R^d)} \aleq \| f \|_{L^q(Q)},\ 1 < q < \infty.
	\end{align}
	\item If, moreover, $f = \Div \vc{g}$, $\vc{g} \in L^r(Q; R^d)$, $\vc{g} \cdot \vc{n}|_{\partial Q} = 0$, then 
	\begin{equation} \label{pr2}
		\| \mathcal{B}[\Div \vc{g} ] \|_{L^r(Q; R^d)} \aleq \| \vc{g} \|_{L^r(Q; R^d)},\ 1 < r < \infty,
	\end{equation}
\end{itemize}
see Bogovskii \cite{BOG}, Galdi \cite{GAL} or Gei{\ss}ert, Heck and Hieber\cite 
{GEHEHI}. 
Note that the operator $\mathcal{B}$ is nothing other than a suitable selected 
inverse of the divergence operator $\Div$.

The next step is to use the quantity 
\[
\bfphi = \mathcal{B}\left[ \vr^\alpha - \avintO{ \vr^\alpha } \right] 
\ \mbox{for a suitable}\ \alpha > 0 
\]
as a test function in the momentum equation \eqref{i11}. This operation is not completely legal as $\bfphi$ does not enjoy the required regularity, however the resulting expression \eqref{pr4} below can be justified by a density argument, 
see \cite[Section 4.4.1]{FeiKwoNov} for details. After a straightforward manipulation, for which we refer e.g. to \cite[Chapter 8]{FeiNovOpen}, we obtain:
\begin{align} 
\int_T^{T+1} &\intO{ p(\vr) \vr^{\alpha} } + \int_T^{T+1} \left( \int_{\Ov{\Omega}} \vr^\alpha \D \mathfrak{E}(t) \right) \dt = 
\int_T^{T+1} \left( \intO{ p(\vr) } \avintO{ \vr^\alpha} \right) \dt 
\br &+ \int_T^{T + 1} \left( \int_{\Ov{\Omega}} \D \mathfrak{E} (t) \avintO{ 
	\vr^\alpha } \right) \dt + \int_{T}^{T+1} \intO{ \mathbb{S} : 
	\Grad \mathcal{B}\left[ \vr^\alpha - \avintO{ \vr^\alpha } \right] } \dt \br &- \int_{T}^{T+1} \intO{ \vr (\vu \otimes \vu) : \Grad \mathcal{B}\left[ \vr^\alpha - \avintO{ \vr^\alpha } \right] } \dt 
+ \left[ \intO{ \vr \vu \cdot \mathcal{B}\left[ \vr^\alpha - \avintO{ \vr^\alpha } \right] } \right]_{t = T}^{t = T+1} \br 
&+ \int_{T}^{T+1} \intO{ \vr \vu \cdot \partial_t \mathcal{B}\left[ \vr^\alpha - \avintO{ \vr^\alpha } \right]} \dt.
\label{pr3}
\end{align}	

In order to evaluate the last integral in \eqref{pr3}, we have to assume that 
$(\vr, \vu)$ satisfies the renormalized equation of continuity \eqref{p1}. If this is the case, then 
\begin{align}
\partial_t 	\mathcal{B}\left[ \vr^\alpha - \avintO{ \vr^\alpha } \right] = 
- \mathcal{B} [\Div (\vr^\alpha \vu)] + (\alpha - 1) \mathcal{B} 
\left[ \vr^\alpha \Div \vu - \avintO{ \vr^\alpha \Div \vu } \right]. 
\nonumber
\end{align}
Thus \eqref{pr3} rewrites as 
\begin{align} 
	\int_T^{T+1} &\intO{ p(\vr) \vr^{\alpha} } \leq  
	\int_T^{T+1} \left( \intO{ p(\vr) } \avintO{ \vr^\alpha} \right) \dt 
	\br &+ \int_T^{T + 1} \left( \int_{\Ov{\Omega}} \D \mathfrak{E} (t) \avintO{ 
		\vr^\alpha } \right) \dt + \int_{T}^{T+1} \intO{ \mathbb{S} : 
		\Grad \mathcal{B}\left[ \vr^\alpha - \avintO{ \vr^\alpha } \right] } \dt \br &- \int_{T}^{T+1} \intO{ \vr (\vu \otimes \vu) : \Grad \mathcal{B}\left[ \vr^\alpha - \avintO{ \vr^\alpha } \right] } \dt 
	+ \left[ \intO{ \vr \vu \cdot \mathcal{B}\left[ \vr^\alpha - \avintO{ \vr^\alpha } \right] } \right]_{t = T}^{t = T+1} \br 
	&-  \int_{T}^{T+1} \intO{ \vr \vu \cdot \mathcal{B} [\Div (\vr^\alpha \vu)] } \dt \br &+ (1 - \alpha) \int_{T}^{T+1} \intO{ \vr \vu \cdot \mathcal{B} 
		\left[ \vr^\alpha \Div \vu - \avintO{ \vr^\alpha \Div \vu } \right]  } \dt.
	\label{pr4}
\end{align}	

In view of the mass conservation 
\[
\intO{ \vr(t, \cdot) } = \intO{\vr_0 }
\]
we have 
\[
\vr^\alpha \in L^\infty(0, \infty; L^{\frac{1}{\alpha}}(\Omega))\ \mbox{for any}\ 
\alpha \geq 1.
\]
Consequently, using the available uniform bounds provided by the energy inequality, together with hypothesis \eqref{i19}, we obtain the following result, cf. \cite[Section 4.4.1]{FeiKwoNov}.

\begin{Lemma}[\bf Pressure estimates] \label{prL1}
Under the hypotheses of Theorem \ref{iT1}, suppose that $(\vr, \vu)$ is a dissipative solution satisfying the renormalized continuity equation \eqref{p1} and $\eqref{e12}$.

Then there are constants $C$ and $\alpha > 0$, depending only on $a$, $\gamma$, $q$, and the initial energy of $(\vr_0, \vu_0)$,  such that 
\begin{equation} \label{pr5}
\sup_{T \geq 0} \int_{T}^{T+1} \left( \intO{ p(\vr) \vr^\alpha } \right) \dt \leq C .
\end{equation}	
\end{Lemma}

\section{Renormalization}
\label{r}

Our next task is to show that the problem admits dissipative solutions satisfying the equation of continuity in the renormalized sense \eqref{p1}. 
As already pointed out, this follows immediately from the DiPerna--Lions theory 
as long as 
\[
\gamma \geq \frac{q}{q-1} 
\]
in \eqref{i18}. This is, however, quite restrictive, in particular in the Newtonian case $q = 2$. 

\subsection{Preliminaries, oscillation defect measure}

To handle the problem, we first introduce the \emph{oscillation defect measure} 
associated to a sequence 
\[
\vre \to \vr \ \mbox{weakly in}\ L^\infty(0,T; L^\gamma(\Omega)).
\]
For $Q \subset (0,T) \times \Omega$ we set 
\[
{\bf osc}_r[\vre \to \vr](Q) = \sup_{k \geq 1} \left( \limsup_{\ep \to 0} 
\int_Q \left| T_k(\vre) - T_k(\vr) \right|^r \ \dxdt \right) ,\ 
\mbox{where}\ T_k(z) = \min\{ z, k \}.
\]	

Next, we report a nowadays well know result that can be seen as a special case of \cite[Appendix, Theorem 19]{FeiNovOpen}. 

\begin{Proposition}[\bf Renormalization] \label{rP1}
	
Let 
\begin{align}
\vre &\to \vr \ \mbox{weakly-(*) in}\ L^\infty(0,T; L^\gamma(\Omega)),\ \gamma > 1, \br
\vue &\to \vu \ \mbox{weakly in}\ L^q(0,T; W^{1,q}(\Omega; R^d)),\ q > 1, 	\ 
\frac{1}{\gamma} + \frac{1}{q^*} < 1,
\nonumber
\end{align}
where $(\vre, \vue)$ solve the equation of continuity \eqref{i9} as well as its renormalized version \eqref{p1}. In addition, suppose 
\begin{equation} 
{\bf osc}_r[ \vre \to \vr] < \infty,\ \mbox{where}\ \frac{1}{r} + \frac{1}{q} < 1 \ \mbox{for some}\ r > 1.
\label{r1}
\end{equation}	

Then the limit $(\vr, \vu)$ solves the renormalized equation of continuity in $(0,T) \times \Omega$.

\end{Proposition}

\subsection{Approximations}	

Consider a regularized problem, where the pressure $p$ is replaced by 
\begin{equation}
p_\ep (\vr) = p(\vr) + \ep \vr^\Gamma,\ \frac{1}{\Gamma} + \frac{1}{q} \leq 1.
\label{r2}
\end{equation}	
Regularizing the initial data as the case may be, we consider a sequence 
of dissipative solutions  $(\vre, \vue)_{\ep > 0}$ satisfying \eqref{e12} and corresponding to the initial data $(\vr_{0,\ep}, \vm_{0, \ep})$ chosen in such a way that 
\begin{align}
\vr_{0,\ep} &\to \vr_0 \ \mbox{in}\ L^\gamma (\Omega), \br
\vm_{0, \ep} &\to \vm_0 \ \mbox{in}\ L^{\frac{2 \gamma}{\gamma+1}}(\Omega; R^d),\ \br
\intO{ \left[ \frac{1}{2} \frac{|\vm_{0,\ep}|^2}{\vr_{0, \ep}} + 
\frac{\ep}{\Gamma - 1} \vr_{0,\ep}^\Gamma + P(\vr_{0,\ep}) \right]} 
& \to \intO{ \left[ \frac{1}{2} \frac{|\vm_{0}|^2}{\vr_{0}} +  P(\vr_{0}) \right]}\ \mbox{as}\ \ep \to 0.
\label{r3}
\end{align}	
As a consequence of \eqref{r2}, the solutions $(\vre, \vue)_{\ep > 0}$ satisfy the renormalized equation of continuity \eqref{p1}. 

Applying Lemma \ref{prL1} we deduce uniform bounds 
\begin{equation} 
\sup_{T \geq 0} \int_T^{T+1} \left( \intO{ \left[ \ep \vre^{\Gamma + \alpha} + p(\vre) \vre^\alpha \right] } \right) \dt \leq C, 
\label{r4}
\end{equation}	
where $C$ is \emph{independent} of $\ep \to 0$.

Passing to suitable subsequences as the case may be, we get 
\[
\vre \to \vr \ \mbox{in}\ C_{\rm weak}([0, \infty; L^\gamma(\Omega)),\ 
\vue \to \vu \ \mbox{in}\ L^q_{\rm loc}([0, \infty); W^{1,q}_0(\Omega; R^d)),  
\]
where the limit $(\vr, \vu)$ is a dissipative solution emanating from 
the initial data $(\vr_0, \vu_0)$ satisfying 
\[
\mathfrak{R} - \frac{1}{d} {\rm trace}[\mathfrak{R}] = 0.
\]
Indeed it follows from the uniform bounds \eqref{r4} that the artificial pressure $\ep \vr^\Gamma$ disappears in the asymptotic limit.

\subsection{Renormalized equation of continuity}

Our ultimate task is to show that the limit $(\vr, \vu)$ satisfies the renormalized equation \eqref{p1}. This will follow from Proposition \ref{rP1} 
as soon as we show the bound \eqref{r1} on the oscillation defect measure.

Motivated by the Navier--Stokes theory, we consider the quantity 
\[
\bfphi = \phi \Grad \Del^{-1}[ \phi T_k(\vre) ] ,\ \phi \in C^\infty_c(\Omega) 
\]
as a test function in the momentum equation \eqref{i11}. Here 
the symbol $\Del^{-1}$ stands for the inverse of the \an{Laplacian} operator on $R^d$ defined via a convolution with the Poisson kernel. Similarly to the preceding section, this step can be rigorously justified by suitable regularization, cf. also \cite[Chapter 8, Section 8.1]{FeiNovOpen}.  After a straightforward manipulation, we obtain 
\begin{align} 
			\int_T^{T+1} &\intO{ \left( p(\vre) + \ep \vre^\Gamma \right)  \Big( \phi^2 T_k(\vre) + \Grad \phi \cdot \Grad \Del^{-1} [\phi  T_k(\vre)] \Big)  } \dt \br + &(\gamma - 1) \int_T^{T+1}
\int_{\Ov{\Omega}} \Big( \phi^2 T_k(\vre) + \Grad \phi \cdot \Grad \Del^{-1} [\phi  T_k(\vre)] \Big) \D \mathfrak{E}_\ep \br			  &=
	\left[ \intO{ \phi \vre \vue \cdot \Grad \Del^{-1} [\phi  T_k(\vre)] }  \right]_{t=T}^{t = T + 1} \br
	&- \int_T^{T+1} \intO{ \phi \vre \vue \cdot \partial_t \Big( \Grad \Del^{-1} [\phi  T_k(\vre)] \Big) } \dt \br 
	&- \int_T^{T+1} \intO{ \phi \vre \vue \otimes \vue : \Grad^2 \Del^{-1} [\phi  T_k(\vre)] } \dt\br
	&- \int_T^{T+1} \intO{ \vre \vue \otimes \vue \cdot \Grad \phi \cdot \Grad \Del^{-1} [\phi  T_k(\vre)] } \dt
	\br
	&+ \int_T^{T+1} \intO{ \phi \mathbb{S}_\ep  : \Grad^2 \Del^{-1} [\phi  T_k(\vre)] } \dt 
	+\int_T^{T+1} \intO{ \mathbb{S}_\ep  \cdot \Grad \phi \cdot \Grad \Del^{-1} [\phi  T_k(\vre)] } \dt,
\label{r5}
\end{align}	 
where, by virtue of the renormalized equation \ref{p1}, 
\begin{equation}
	\partial_t \Big( \Grad \Del^{-1} [\phi T_k (\vre)] \Big) 
	= - \Grad \Del^{-1} \Big[ \phi \Div ( T_k(\vre) \vue) \Big] 
	+ \Grad \Del^{-1} \Big[ \phi (T_k(\vre) - T'_k(\vre) \vre) \Div \vue \Big].
\label{r6}	 
\end{equation}

Similarly to the compressible Navier--Stokes problem, the idea would be to pass to compare the asymptotic limits in \eqref{r5} and \eqref{r6}, with the limit 
in the momentum equation to obtain the celebrated Lions identity 
\begin{equation} 
\Ov{ p(\vr) T_k(\vr) } - \Ov{p(\vr)}\ \Ov{T_k(\vr)} = \Ov{ \left( \Grad \Del^{-1} \Grad: 
\mathds{1}_{\Omega} \mathbb{S} \right) T_k(\vr)} - 	\left( \Grad \Del^{-1} \Grad: 
\mathds{1}_{\Omega} \mathbb{S} \right) \Ov{T_k(\vr)}, 
\label{r7}	
\end{equation} 
where $\Ov{v B(\vr)}$ denotes a weak limit of $(v_\ep B(\vre))_{\ep > 0}$, 
cf. \cite[Chapter 8, Section 8.1.8]{FeiNovOpen}. In the linear case, the expression $\left( \Grad \Del^{-1} \Grad: 
\mathds{1}_{\Omega} \mathbb{S} \right)$ can be replaced by $\Div \vu$ yielding 
the effective viscous flux identity. 

To repeat the same process in the present context, we need the extra Reynolds stress term to vanish in the asymptotic limit, specifically,
\begin{equation} 
\int_T^{T+1}
\int_{\Ov{\Omega}} \Big( \phi^2 T_k(\vre) + \Grad \phi \cdot \Grad \Del^{-1} [\phi  T_k(\vre)] \Big) \D \mathfrak{E}_\ep \to 0 \ \mbox{as}\ \ep \to 0
\label{r8}
\end{equation}
for any \emph{fixed} $k > 0$. Fortunately, this is possible thanks to 
Proposition \ref{sP1} that guarantees the existence of the sequence $(\vre, \vue)$ with the energy defect satisfying \eqref{e5}. Thus considering 
such a sequence, the desired convergence in \eqref{r8} holds. 

Arguing exactly 
as in the Navier--Stokes case (cf. \cite[Chapter 8]{FeiNovOpen}, we deduce 
that {\bf (i)} identity \eqref{r7} holds, {\bf (ii)} the limit momentum equation contains the pressure $\Ov{p(\vr)}$, and, by virtue of the uniform bounds \eqref{r4}, 
\begin{equation} 
\sup_{T \geq 0} \int_T^{T+1} \intO{ |\Ov{p(\vr)}|^{\frac{\gamma + \alpha}{\gamma}} } \dt \leq C, \ \alpha > 0.
\label{r9}
\end{equation}	 
In particular, the resulting diagonal Reynolds stress 
\[
\mathfrak{E} = (\Ov{p(\vr)} - p(\vr)) \geq 0
\]
is absolutely continuous with respect to the Lebesgue measure satisfying
\begin{equation} \label{r10}
	\sup_{T \geq 0} \int_T^{T+1} \intO{ \mathfrak{C}^{\frac{\gamma + \alpha}{\gamma}}  } \dt \leq C,\ \alpha > 0,  
\end{equation}  
where the constants $C$ and $\alpha$ depend only on the structural constants 
$a$, $\gamma$, $q$, $\mu_0$, $\mu_1$ and the initial energy.

It remains to show that the limit is also a renormalized solution of the equation of continuity. In view of Proposition \ref{rP1}, it is enough 
to show boundedness of the oscillation defect measure \eqref{r1}. This can be deduced from identity \eqref{r7} exactly as in the Navier--Stokes case. First 
we {observe}, exactly as in the proof of \cite[Chapter 8, Lemma 9]{FeiNovOpen}, {that}
\begin{equation} 
\limsup_{\ep \to 0} \int_T^{T+1} \intO{ |T_k(\vre) - T_k(\vr) |^{\gamma + 1} } \dt \leq \frac{1}{a} \int_T^{T+1} \intO{ \Big[ \Ov{ p(\vr) T_k(\vr) } - \Ov{p(\vr)}\ \Ov{T_k(\vr)} \Big] } \dt. 
\label{r11}	
\end{equation}
The quantity on the {right}--hand side can be controlled by means of \eqref{r7}:
\begin{align}
\int_T^{T+1} &\intO{ \Ov{ \left( \Grad \Del^{-1} \Grad: 
		\mathds{1}_{\Omega} \mathbb{S} \right) T_k(\vr)} - 	\left( \Grad \Del^{-1} \Grad: 
	\mathds{1}_{\Omega} \mathbb{S} \right) \Ov{T_k(\vr)} } \dt \br
&= \lim_{\ep \to 0} \int_T^{T+1} \intO{ \left( \Grad \Del^{-1} \Grad: 
	\mathds{1}_{\Omega} \mathbb{S}_\ep \right) \Big( T_k(\vre ) - T_k(\vr)\Big) } \dt \br &+ \int_T^{T+1} \intO{ \left( \Grad \Del^{-1} \Grad: 
	\mathds{1}_{\Omega} \mathbb{S} \right) \Big( T_k(\vt) - \Ov{T_k(\vr)} \Big) } \dt	\br &\aleq 
\sup_{\ep > 0} \| \mathbb{S}_\ep \|_{L^{q'}((0,T) \times \Omega))} 
\limsup_{\ep \to 0}	\| T_k(\vre) - T_k(\vr) \|_{L^q((0,T) \times \Omega)}. 
\label{r12}
\end{align}	
Consequently, relation \eqref{r11}, \eqref{r12} yield the desired bound \eqref{r1} if $\gamma + 1> q$ in agreement with hypothesis \eqref{i18}. 

We have obtained the following result that may be of independent interest. 

\begin{Proposition}[\bf Regularity of dissipative solutions] \label{rP2}
Let $\Omega \subset R^d$, $d=2,3$ be a bounded Lipschitz domain. Suppose 
the initial data are as in \eqref{i8}, and 
\[
\avintO{\vr_0 } = \Ov{\vr} > 0.
\]
Let $F$ and $p$ be given by 
\eqref{i16}, \eqref{i17}, respectively, where 
\begin{align} 
		\frac{1}{\gamma} + \frac{2}{q^*} &< 1,
		\br
		\gamma &> \min \left\{ q - 1; \frac{q}{q - 1} \right\}, \label{r13}.
	\end{align}

Then the problem admits a global in time dissipative solution $(\vr, \vu)$ enjoying the following properties:
\begin{itemize}
	\item The functions $(\vr, \vu)$ solve the renormalized equation \eqref{p1}. 
	\item The Reynolds stress is diagonal, 
	\[
	\mathfrak{R} = (\gamma - 1) \mathfrak{E} \mathbb{I}. 
	\]
	
	\item The measure $\mathfrak{C}$ is absolutely continuous with respect to the Lebesgue measure, and 
	\begin{equation} 
		\sup_{T \geq 0} \int_T^{T+1} \intO{ \left( \mathfrak{C}^{\frac{\gamma + \alpha}{\gamma}} + p(\vr)^{\frac{\gamma + \alpha}{\gamma}} \right) } \dt \leq C,\ \alpha > 0,   
	\label{r14}
	\end{equation}
where the constants $C$ and $\alpha$ depend only on the structural constants 
$a$, $\gamma$, $q$, $\mu_0$, $\mu_1$ and the initial energy.
\end{itemize}	

\end{Proposition}

\section{Exponential decay to equilibrium}
\label{D}

We are ready to complete the proof of Theorem \ref{iT1}. First, we introduce the relative mean flow energy 
\[
E \left(\vr, \vm \Big| \Ov{\vr} , 0 \right) = \frac{1}{2} \frac{|\vm|^2}{\vr} + 
P(\vr) - P'(\Ov{\vr})(\vr - \Ov{\vr}) - P(\Ov{\vr}).
\]
It is easy to check the quantity 
\[
\intO{ E \left(\vr, \vm \Big| \Ov{\vr} , 0 \right) } + \int_{\Ov{\Omega}} \D \mathfrak{E} 
\]	 
satisfies the same energy inequality \eqref{i13} as $\mathcal{E}$, where 
the right--hand side in \eqref{i13} is replaced by 
\[
\psi(0) \intO{ \left[ \frac{1}{2} \frac{|\vm_0|^2}{\vr_0} + P(\vr_0) - P(\Ov{\vr}) \right] }.
\]

In order to deduce the desired exponential decay, we have to show that the dissipation term 
\[
\intO{ \left[ F(\Ds \vu) + F^*(\mathbb{S}) \right] } 
\]
dominates all terms in
\[ 
\intO{ \left[ \frac{1}{2} \frac{|\vm|^2}{\vr} + P(\vr) - 
P'(\Ov{\vr})(\vr - \Ov{\vr})	
-	P(\Ov{\vr}) \right] }.
\]
The process is a bit lengthy inspired by \cite{FeiLuSun}. 

First, let us recall the estimates 
\begin{equation} \label{est1}
\| \vu \|^q_{W^{1,q}(\Omega; R^d)} + 
\| \vu \|^2_{W^{1,2}(\Omega; R^d)} \aleq \intO{ \left(F(\Ds \vu) + \frac{\mu_0}{q} \mu^{\frac{q}{2}}_1\right)\!}
\quad \mbox{if}\ q \geq 2, 
\end{equation} 	
and 
\begin{equation} \label{est2}
\min \left\{ \| \vu \|_{W^{1,q}}^q ; \| \vu \|_{W^{1,q}}^2 \right\} \aleq 
\intO{\left( F(\Ds \vu) {+ \frac{\mu_0}{q} \mu^{\frac{q}{2}}_1}\right)} \quad \mbox{if}\ 1 < q < 2.
\end{equation}
While \eqref{est1} is straightforward, the proof of \eqref{est2}, can be found in 
\cite[Section 3.1]{AbbBulKap26}. \\

\subsection{Pressure estimates revisited}

We revisit the pressure estimates in Section \ref{pr} and consider a test function 
\[
\bfphi[\vr] = \psi \mathcal{B} \left[ T_k(\vr) - T_k(\Ov{\vr}) - 
\avintO{ \Big( T_k(\vr) - T_k(\Ov{\vr}) \Big) } \right],\ 
\psi \in C^1_c(0, \infty),\ \psi \geq 0.
\]
as a test function in the momentum equation \eqref{i11}, where 
we replace $p(\vr)$ by $p(\vr) - p(\Ov{\vr})$. In addition, we fix the parameter of the cut-off function to be 
\begin{equation} \label{D1}
k = \Ov{\vr} + 1. 
\end{equation}

Going back to Section \ref{pr} we deduce the integral identity 
\begin{align} 
\int_0^\infty &\psi \intO{ \Big( p(\vr) - p(\Ov{\vr}) \Big) \Big( T_k(\vr) - T_k (\Ov{\vr}) \Big) } \dt \br
&= \int_0^\infty \psi \intO{ \Big( p(\vr) - p(\Ov{\vr} \Big) } \intO{ 
\Big(	T_k(\vr) - T_k(\Ov{\vr} \Big) } \dt \br 
&\quad - (\gamma - 1) \int_0^\infty \psi \intO{ \mathfrak{E} \left[ T_k(\vr) - T_k(\Ov{\vr}) - 
	\avintO{ \Big( T_k(\vr) - T_k(\Ov{\vr}) \Big) } \right] } \br 
&\quad + \int_0^\infty \psi \intO{ \mathbb{S} : \Grad \mathcal{B} \left[ T_k(\vr) - T_k(\Ov{\vr}) - 
	\avintO{ \Big( T_k(\vr) - T_k(\Ov{\vr}) \Big) } \right] } \dt \br 
&\quad - \int_0^\infty \psi \intO{ \vr (\vu \otimes \vu)  : \Grad \mathcal{B} \left[ T_k(\vr) - T_k(\Ov{\vr}) - 
	\avintO{ \Big( T_k(\vr) - T_k(\Ov{\vr}) \Big) } \right] } \dt \br 
&\quad - \int_0^\infty \partial_t \psi \intO{ \vr \vu \cdot \mathcal{B} \left[ T_k(\vr) - T_k(\Ov{\vr}) - 
	\avintO{ \Big( T_k(\vr) - T_k(\Ov{\vr}) \Big) } \right] } \dt \br 
&\quad - \int_0^\infty \psi \intO{ \vr \vu \cdot \partial_t \mathcal{B} \left[ T_k(\vr) - T_k(\Ov{\vr}) - 
	\avintO{ \Big( T_k(\vr) - T_k(\Ov{\vr}) \Big) } \right] } \dt
\label{D2}
\end{align}	
In addition, the last integral can be rewritten with the help of the 
renormalized equation. First, we simplify 
\[
\left[ T_k(\vr) - T_k(\Ov{\vr}) - 
\avintO{ \Big( T_k(\vr) - T_k(\Ov{\vr}) \Big) } \right] = 
\left[ T_k(\vr)  - \avintO{ T_k(\Ov{\vr})  } \right], 
\]
where 
\[
\partial_t T_k(\vr) = - \Div (T_k(\vr) \vu) + \Big( T_k(\vr) - T'_k(\vr) \vr \Big) \Div \vu, 
\]
and
\[
\partial_t \avintO {T_k(\vr)} = \avintO{ \Big( T_k(\vr) - T'_k(\vr) \vr  \Big) \Div \vu}.
\]
Consequently, relation \eqref{D1} can be rewritten in the form 
\begin{align} 
	\int_0^\infty &\psi \intO{ \Big( p(\vr) - p(\Ov{\vr}) \Big) \Big( T_k(\vr) - T_k (\Ov{\vr}) \Big) } \dt \br
	&= \int_0^\infty \psi \intO{ \Big( p(\vr) - p(\Ov{\vr}) \Big) } \intO{ 
		\Big(	T_k(\vr) - T_k(\Ov{\vr}) \Big) } \dt \br 
	&\quad - (\gamma - 1) \int_0^\infty \psi \intO{ \mathfrak{E} \left[ T_k(\vr) - 
		\avintO{ T_k(\vr)  } \right] } \br 
	&\quad + \int_0^\infty \psi \intO{ \mathbb{S} : \Grad \mathcal{B} \left[ T_k(\vr) - T_k(\Ov{\vr}) - 
		\avintO{ \Big( T_k(\vr) - T_k(\Ov{\vr}) \Big) } \right] } \dt \br 
	&\quad - \int_0^\infty \psi \intO{ \vr (\vu \otimes \vu)  : \Grad \mathcal{B} \left[ T_k(\vr) - 
		\avintO{ T_k(\vr)  } \right] } \dt \br 
	&\quad +  \int_0^\infty \psi \intO{ \vr \vu \cdot \mathcal{B} \left[ \Big(T'_k(\vr) \vr -  T_k(\vr) \Big) \Div \vu - \avintO{ 
	\Big(T'_k(\vr) \vr -  T_k(\vr) \Big) \Div \vu	}  \right] } \dt \br 
	&\quad + \int_0^\infty \psi \intO{ \vr \vu \cdot \mathcal{B} \left[ \Div (T_k(\vr) \vu)   \right] } \dt \br
	&\quad - \int_0^\infty \partial_t \psi \intO{ \vr \vu \cdot \mathcal{B} \left[ \left[ T_k(\vr) - T_k(\Ov{\vr}) - 
		\avintO{ \Big( T_k(\vr) - T_k(\Ov{\vr}) \Big) } \right] \right] } \dt = 
	\sum_{n=1}^7 I_n.
	\label{D3}
\end{align}

The first observation is that 
\begin{equation}
P(\vr) - P'(\Ov{\vr})(\vr - \Ov{\vr}) - P(\Ov{\vr}) 
= \frac{1}{\gamma - 1} \Big( p(\vr) - p'(\Ov{\vr})(\vr - \Ov{\vr}) - p(\Ov{\vr}) \Big) \approx \Big( p(\vr) - p(\Ov{\vr}) \Big) \Big( T_k (\vr) - T_k (\Ov{\vr}) \Big)
\label{D4}
\end{equation}
for $k$ being fixed by \eqref{D1}. Although it may seem that \eqref{D4} depends on the specific form of $p$, the same is true if $p$ is strictly increasing and 
$p \approx P$ for large values of $\vr$.

In the remaining part of this section, we show how all integrals on the right--hand side 
of \eqref{D3} can be controlled by the viscous dissipation 
$\intO{ \Big[ F(\Ds \vu) + F^*(\mathbb{S}) \Big] }$.

\subsubsection{Integral $I_1$ - convexity of the pressure}

Since $p$ is convex, and this property is essential here, we have 
\[
\intO{ p(\vr) - p(\Ov{\vr}) } = 
\intO{ \Big( p(\vr) - p'(\Ov{\vr})(\vr - \Ov{\vr}) - p(\Ov{\vr}) \Big) } \geq 0. 
\]
By the same token, since $T_k$ is concave, 
\[
\intO{ T_k(\vr) - T_k(\Ov{\vr}) } \leq 0. 
\]
Thus we conclude $I_1 \leq 0$. 

\subsubsection{Integral $I_2$ - energy defect}

As for $I_2$, we simply conclude 
\[
\intO{ \mathfrak{C} \left[ T_k(\vr) - \avintO{ T_k(\vr) } \right] } 
\aleq k \intO{ \mathfrak{C} }.
\]

\subsubsection{Integral $I_3$} 

The integral $I_3$ can be controlled by means of the Fenchel--Young inequality, 
\begin{align}
&\intO{ \mathbb{S} : \Grad \mathcal{B} \left[ T_k(\vr) - T_k(\Ov{\vr}) - 
	\avintO{ \Big( T_k(\vr) - T_k(\Ov{\vr}) \Big) } \right] } \br &\quad \leq \ep \intO{ F \left( \Grad \mathcal{B} \left[ T_k(\vr) - T_k(\Ov{\vr}) - 
	\avintO{ \Big( T_k(\vr) - T_k(\Ov{\vr}) \Big) } \right] \right) } \br 
&\quad + c(\ep) \intO{ F^*(\mathbb{S}) }. 
\nonumber
\end{align} 

Now, observe that 
\[
F(|Z|) \aleq |Z|^2 + |Z|^q \ \mbox{if}\ q \geq 2,\ 
F(Z) \aleq |Z|^2 \ \mbox{if}\ 1 < q < 2. 
\]

Accordingly, we get 
\begin{align} 
\ep &\intO{ F \left( \Grad \mathcal{B} \left[ T_k(\vr) - T_k(\Ov{\vr}) - 
	\avintO{ \Big( T_k(\vr) - T_k(\Ov{\vr}) \Big) } \right] \right) } \br &\aleq 
\ep \left\|  \Grad \mathcal{B} \left[ T_k(\vr) - T_k(\Ov{\vr}) - 
\avintO{ \Big( T_k(\vr) - T_k(\Ov{\vr}) \Big) } \right] \right\|_{L^q(\Omega; R^d)}^q \br 
&+ \ep \left\|  \Grad \mathcal{B} \left[ T_k(\vr) - T_k(\Ov{\vr}) - 
\avintO{ \Big( T_k(\vr) - T_k(\Ov{\vr}) \Big) } \right] \right\|_{L^2(\Omega; R^d)}^2 \br 
&\aleq \ep \left\|   T_k(\vr) - T_k(\Ov{\vr}) - 
\avintO{ \Big( T_k(\vr) - T_k(\Ov{\vr}) \Big) }  \right\|_{L^q(\Omega; R^d)}^q \br 
&+ \ep \left\|   T_k(\vr) - T_k(\Ov{\vr}) - 
\avintO{ \Big( T_k(\vr) - T_k(\Ov{\vr}) \Big) }  \right\|_{L^2(\Omega; R^d)}^2 \br 
&\aleq \ep \left\|   T_k(\vr) - T_k(\Ov{\vr})  \right\|_{L^q(\Omega; R^d)}^q + \ep \left\|   T_k(\vr) - T_k(\Ov{\vr})  \right\|_{L^2(\Omega; R^d)}^2
\label{D6}
\end{align}	
if $q \geq 2$. 

Similarly, 
\begin{align} 
	\ep &\intO{ F \left( \Grad \mathcal{B} \left[ T_k(\vr) - T_k(\Ov{\vr}) - 
		\avintO{ \Big( T_k(\vr) - T_k(\Ov{\vr}) \Big) } \right] \right) } \br 
	&\aleq \ep \left\|  \Grad \mathcal{B} \left[ T_k(\vr) - T_k(\Ov{\vr}) - 
	\avintO{ \Big( T_k(\vr) - T_k(\Ov{\vr}) \Big) } \right] \right\|_{L^2(\Omega; R^d)}^2 \br 
	&+ \ep \left\|   T_k(\vr) - T_k(\Ov{\vr}) - 
	\avintO{ \Big( T_k(\vr) - T_k(\Ov{\vr}) \Big) }  \right\|_{L^2(\Omega; R^d)}^2 \br 
	&\aleq  \ep \left\|   T_k(\vr) - T_k(\Ov{\vr})  \right\|_{L^2(\Omega; R^d)}^2
	\label{D6a}
\end{align}	
if $1 < q < 2$.

Finally, we write 
\[
\left\|   T_k(\vr) - T_k(\Ov{\vr})  \right\|_{L^2(\Omega; R^d)}^2 = 
\intO{ |T_k(\vr) - T_k(\Ov{\vr}) |^2 } \aleq 
\intO{ \Big( p(\vr) - p(\Ov{\vr}) \Big) \Big( T_k(\vr) - T_k(\Ov{\vr}) \Big)}, 
\]
and, similarly, 
\begin{align}
\left\|   T_k(\vr) - T_k(\Ov{\vr})  \right\|_{L^q(\Omega; R^d)}^q &= 
\intO{ |T_k(\vr) - T_k(\Ov{\vr}) |^q } \br &\leq 
c(k) \intO{ |T_k(\vr) - T_k(\Ov{\vr}) |^2 } \aleq
\intO{ \Big( p(\vr) - p(\Ov{\vr}) \Big) \Big( T_k(\vr) - T_k(\Ov{\vr}) \Big)}, 
\nonumber
\end{align}
as soon as $q \geq 2$.

Thus we conclude that for any $\ep > 0$ there is $c(\ep)$ such that 
\begin{align} 
	&\intO{ \mathbb{S} : \Grad \mathcal{B} \left[ T_k(\vr) - T_k(\Ov{\vr}) - 
		\avintO{ \Big( T_k(\vr) - T_k(\Ov{\vr}) \Big) } \right] } \br
	&\quad \leq \ep \intO{ \Big( p(\vr) - p(\Ov{\vr}) \Big) \Big( T_k(\vr) - T_k(\Ov{\vr}) \Big)} + c(\ep) \intO{ \Big[ F(\Ds \vu) + F^*(\mathbb{S}) \Big] }. 
\label{D7}
\end{align}	

\subsubsection{Integrals $I_4 - I_6$}
\label{sD1}

The integral $I_4-I_6$ have a common structure being quadratic with respect to the velocity field. We distinguish several cases depending on the specific values 
of the parameters $\Gamma$, $q$ and the dimension $d$.

\medskip

\noindent
$\bullet$ {\bf The cases $q = 2$, $d=3$ or $q \geq 2$ arbitrary, $d=2$}

\medskip

We start with $q = 2$, $d = 3$, for which, by virtue of hypothesis \eqref{i19}, 
$\gamma > \frac{3}{2}$, and $W^{1,2} \hookrightarrow L^6$. Consequently, 
\begin{align} 
&\intO{ \vr (\vu \otimes \vu)  : \Grad \mathcal{B} \left[ T_k(\vr) - 
	\avintO{ T_k(\vr)  } \right] } \br &\leq 
\| \vr \|_{L^\gamma(\Omega; R^3)} \| \vu \|^2_{L^6(\Omega; R^3)} 
\left\| \Grad \mathcal{B} \left[ T_k(\vr) - 
\avintO{ T_k(\vr)  } \right] \right\|_{L^r(\Omega)},\ 
\frac{1}{r} = 1 - \frac{1}{\gamma} + \frac{1}{3}. 
\nonumber
\end{align}	 
Thanks to the uniform energy bounds, $\| \vr \|_{L^\gamma(\Omega)}$ is controlled by the initial energy, and we may conclude
\begin{equation} 
\intO{ \vr (\vu \otimes \vu)  : \Grad \mathcal{B} \left[ T_k(\vr) - 
	\avintO{ T_k(\vr)  } \right] } \aleq \| \vu \|^2_{W^{1,2}(\Omega; R^3)}
\aleq \intO{ \left[ F(\Ds\vu) + F^*(\mathbb{S}) \right] }.	
\label{D8}
\end{equation}

Similarly, 
\begin{align}	 
&\intO{ \vr \vu \cdot \mathcal{B} \left[ \Big(T'_k(\vr) \vr -  T_k(\vr) \Big) \Div \vu - \avintO{ 
		\Big(T'_k(\vr) \vr -  T_k(\vr) \Big) \Div \vu	}  \right] } \br
&\quad \aleq \| \vr \|_{L^\gamma(\Omega)} \| \vu \|_{L^6(\Omega; R^3)} 
\left\| \mathcal{B}	\left[ \Big(T'_k(\vr) \vr -  T_k(\vr) \Big) \Div \vu - \avintO{ 
	\Big(T'_k(\vr) \vr -  T_k(\vr) \Big) \Div \vu	}  \right] \right\|_{L^6(\Omega; R^3)}, 
\nonumber
\end{align}
where 
\begin{align}
&\left\| \mathcal{B}	\left[ \Big(T'_k(\vr) \vr -  T_k(\vr) \Big) \Div \vu - \avintO{ 
	\Big(T'_k(\vr) \vr -  T_k(\vr) \Big) \Div \vu	}  \right] \right\|_{L^6(\Omega; R^3)} \br 
&\quad \aleq \left\| \mathcal{B} 	\left[ \Big(T'_k(\vr) \vr -  T_k(\vr) \Big) \Div \vu - \avintO{ 
	\Big(T'_k(\vr) \vr -  T_k(\vr) \Big) \Div \vu	}  \right] \right\|_{W^{1,2}(\Omega; R^3)} \br 
&\quad \aleq \left\|  	\left[ \Big(T'_k(\vr) \vr -  T_k(\vr) \Big) \Div \vu - \avintO{ 
	\Big(T'_k(\vr) \vr -  T_k(\vr) \Big) \Div \vu	}  \right] \right\|_{L^{2}(\Omega; R^3)} \aleq \| \vu \|_{W^{1,2}(\Omega)}.
\nonumber
\end{align}
Thus we conclude, similarly to the above,
\begin{align} 
&\intO{ \vr \vu \cdot \mathcal{B} \left[ \Big(T'_k(\vr) \vr -  T_k(\vr) \Big) \Div \vu - \avintO{ 
		\Big(T'_k(\vr) \vr -  T_k(\vr) \Big) \Div \vu	}  \right] }	
\br 
& \quad	\aleq \intO{ \left[ F(\Ds\vu) + F^*(\mathbb{S}) \right] }.	
\label{D9}
\end{align}	

As for $I_6$, we have, by the same token, 
\begin{equation} \label{D10}
\intO{ \vr \vu \cdot \mathcal{B} \left[ \Div (T_k(\vr) \vu)   \right] }  
\aleq \| \vr \|_{L^\gamma(\Omega)} \| \vu \|_{L^6(\Omega; R^3)}^2 \aleq
\intO{ \left[ F(\Ds\vu) + F^*(\mathbb{S}) \right] }.	 
\end{equation}

The case $d=2$ can be handled in a similar fashion. Here $W^{1,2} \hookrightarrow L^r$ for any finite $r$ so it is enough that $\gamma > 1$.

\medskip 

\noindent
$\bullet$ {\bf The case $q > 2$, $d=3$ }

\medskip

We rewrite the integrals $I_4-I_6$ in the form:
\begin{align} 
\int_0^\infty &\psi \intO{ \vr (\vu \otimes \vu)  : \Grad \mathcal{B} \left[ T_k(\vr) - T_k(\Ov{\vr}) - 
	\avintO{ \Big( T_k(\vr) - T_k(\Ov{\vr}) \Big) } \right] } \dt \br 
&= \int_0^\infty \psi \intO{ T_k(\vr) (\vu \otimes \vu)  : \Grad \mathcal{B} \left[ T_k(\vr) - T_k(\Ov{\vr}) - 
	\avintO{ \Big( T_k(\vr) - T_k(\Ov{\vr}) \Big) } \right] } \dt \br &+
\int_0^\infty \psi \intO{ (\vr - T_k(\vr)) (\vu \otimes \vu)  : \Grad \mathcal{B} \left[ T_k(\vr) - T_k(\Ov{\vr}) - 
	\avintO{ \Big( T_k(\vr) - T_k(\Ov{\vr}) \Big) } \right] } \dt \br 
&= I_{4,1} + I_{4,2}; 
\nonumber
\end{align}	
\begin{align} 
&\int_0^\infty \psi \intO{ \vr \vu \cdot \mathcal{B} \left[ \Big(T'_k(\vr) \vr -  T_k(\vr) \Big) \Div \vu - \avintO{ 
		\Big(T'_k(\vr) \vr -  T_k(\vr) \Big) \Div \vu	}  \right] } \dt\br 
	& = \int_0^\infty \psi \intO{ T_k(\vr) \vu \cdot \mathcal{B} \left[ \Big(T'_k(\vr) \vr -  T_k(\vr) \Big) \Div \vu - \avintO{ 
			\Big(T'_k(\vr) \vr -  T_k(\vr) \Big) \Div \vu	}  \right] } \dt
		\br &+
\int_0^\infty \psi \intO{ (\vr -  T_k(\vr)) \vu \cdot \mathcal{B} \left[ \Big(T'_k(\vr) \vr -  T_k(\vr) \Big) \Div \vu - \avintO{ 
		\Big(T'_k(\vr) \vr -  T_k(\vr) \Big) \Div \vu	}  \right] } \dt \br &= I_{5,1} + I_{5,2};		
\nonumber
\end{align}	
\begin{align}
\int_0^\infty &\psi \intO{ \vr \vu \cdot \mathcal{B} \left[ \Div (T_k(\vr) \vu)   \right] } \dt= 
\int_0^\infty \psi \intO{ T_k(\vr) \vu \cdot \mathcal{B} \left[ \Div (T_k(\vr) \vu)   \right] } \br 
&+ \int_0^\infty \psi \intO{ (\vr - T_k(\vr)) \vu \cdot \mathcal{B} \left[ \Div (T_k(\vr) \vu)   \right] } = I_{6,1} + I_{6,2};
	\nonumber
\end{align}	
where $k$ is fixed by \eqref{D1}.
Obviously, the integrals $I_{n,1}$, $n=4,5,6$ can be handled in the same way as in the preceding part. 

To handle $I_{n,1}$, $n=4,5,6$, we first observe, as a consequence of hypothesis \eqref{i19}, 
\[
\frac{1}{\gamma} + \frac{2}{q^*} = \frac{1}{\gamma} + \frac{ 6 - 2q }{3q} < 1.
\]
if $q < 3$ is finite, while the same is obvious for $q \geq 3$. Consequently,
we may repeat the arguments of the preceding part to obtain
\begin{align}
\left| \sum_{n=4}^6 I_{n,2} \right| \aleq \int_0^\infty \psi 
\left\| \vr - T_k(\vr) \right\|_{L^\Gamma(\Omega)} \| \vu \|^2_{W^{1,q}(\Omega)} \dt
\label{D11}
\end{align}	
for any 
\begin{align} 
\max \left\{ 1, \frac{3q}{5q - 6} \right\} < \Gamma < \gamma.	
\label{D12}
\end{align}	
However, this is not enough to conclude as 
\[
\intO{ F(\Ds \vu) } \ageq \| \vu \|^q_{W^{1,q}(\Omega)},\ \mbox{where}\ q > 2.
\]

To fix this problem, we use H\" older's inequality to obtain 
\[
\left\| \vr - T_k(\vr) \right\|_{L^\Gamma (\Omega)} \| \vu \|^2_{W^{1,q}(\Omega)}
\leq \ep \left\| \vr - T_k(\vr) \right\|_{L^\Gamma (\Omega)}^{\frac{q}{q - 2}} + c(\ep) 
\| \vu \|^q_{W^{1,q}(\Omega)}
\]
for any $\ep > 0$. Furthermore, 
\[
\left\| \vr - T_k(\vr) \right\|_{L^\Gamma (\Omega)}^{\frac{q}{q - 2}} = 
\left( \left\| \vr - T_k(\vr) \right\|_{L^\Gamma (\Omega)}^\Gamma 
\right)^{\frac{q}{ \Gamma(q - 2)}}. 
\]
Seeing that 
\[
\frac{q}{q - 2} \frac{5 q - 6}{3q} = \frac{5 q - 6}{3 q - 6} > 1, 
\]
we may fix the exponent $\Gamma$ in the range \eqref{D12} so that
\begin{align} 
&\left\| \vr - T_k(\vr) \right\|_{L^\Gamma (\Omega)}^{\frac{q}{q - 2}} \aleq 
\left\| \vr - T_k (\vr) \right\|_{L^\Gamma(\Omega)}^\Gamma \leq 
\left\| \mathds{1}_{\vr \geq k} \vr \right\|_{L^\Gamma(\Omega)}^\Gamma 
\leq \left\| \mathds{1}_{\vr \geq k} \vr \right\|_{L^\gamma(\Omega)}^\gamma
\br &\quad \leq \intO{ \Big( p(\vr) - p(\Ov{\vr}) \Big) \Big( T_k(\vr) - T_k(\Ov{\vr}). \Big) }.
\nonumber
\end{align}
Thus we may infer, similarly to \eqref{D7}, 
that for any $\ep > 0$, there is $c(\ep)$ such that
\begin{align}
\left| \sum_{n=4}^6 I_{n,2} \right|
\leq \int_0^\infty \psi \left[ \ep \intO{ \Big( p(\vr) - p(\Ov{\vr}) \Big) \Big( T_k(\vr) - T_k(\Ov{\vr}) \Big)} + c(\ep) \intO{ \Big[ F(\Ds \vu) + 
	F^* (\mathbb{S}) \Big]  } \right] \dt.
\label{D13}
\end{align}

\medskip

\noindent
$\bullet$ {\bf The case $1 < q < 2$}

The case $q < 2$ requires a different strategy. 
We restrict ourselves on the most 
complicated integral $I_4$ seeing that the integrals \an{$I_5$, $I_6$ } can be handled
in a similar fashion. To begin, H\" older's inequality yields
\begin{align}
&\left| \intO{ \vr \vu \cdot \mathcal{B} \left[ (T_k'(\vr) \vr - T_k(\vr)) \Div \vu - 
	\avintO{ \Big( (T_k'(\vr) \vr - T_k(\vr)) \Div \vu \Big) } \right] } \right| \br
&\leq \| \vr \vu \|_{L^r(\Omega; R^d)} 
\left\| \mathcal{B} \left[ (T_k'(\vr) \vr - T_k(\vr)) \Div \vu - 
\avintO{ \Big( (T_k'(\vr) \vr - T_k(\vr)) \Div \vu \Big) } \right] \right\|_{L^{q^*}(\Omega; R^d)}, 
	\label{D100}
\end{align}
where 
\[ 
r = (q^*)' = \frac{dq}{(d+1) q - d}.
\]

Next, we estimate
\begin{align}
&\left\| \mathcal{B} \left[ (T_k'(\vr) \vr - T_k(\vr)) \Div \vu - 
\avintO{ \Big( (T_k'(\vr) \vr - T_k(\vr)) \Div \vu \Big) } \right] \right\|_{L^{q^*}(\Omega; R^d)} \br 
&\aleq \left\| \mathcal{B} \left[ (T_k'(\vr) \vr - T_k(\vr)) \Div \vu - 
\avintO{ \Big( (T_k'(\vr) \vr - T_k(\vr)) \Div \vu \Big) } \right] \right\|_{W^{1,q}(\Omega; R^d)} \br 
&\aleq \left\| \left[ (T_k'(\vr) \vr - T_k(\vr)) \Div \vu - 
\avintO{ \Big( (T_k'(\vr) \vr - T_k(\vr)) \Div \vu \Big) } \right] \right\|_{L^{q}(\Omega; R^d)} \br &\aleq \| \Div \vu \|_{L^q(\Omega)} 
\aleq \| \vu \|_{W^{1,q}(\Omega; R^d)}
\nonumber
\end{align}	
Thus going back to \eqref{D100} we may infer that 
\begin{align}
	&\left| \intO{ \vr \vu \cdot \mathcal{B} \left[ (T_k'(\vr) \vr - T_k(\vr)) \Div \vu - 
		\avintO{ \Big( (T_k'(\vr) \vr - T_k(\vr)) \Div \vu \Big) } \right] } \right| \br
	&\aleq \| \vr \vu \|_{L^r(\Omega; R^d)} \| \vu \|_{W^{1,q}(\Omega; R^d)} 
	\label{D101}
\end{align}

The next observation is 
\begin{equation} \label{D103}
\| \vr \vu \|_{L^r(\Omega; R^d)} \aleq \| \vr \|_{L^\gamma(\Omega)} 
\| \vu \|_{L^{q^*}(\Omega)} \ \mbox{as}\ \frac{1}{\gamma} + \frac{1}{q^*} < 1, 
\end{equation}
which yields 
\begin{align}
	&\left| \intO{ \vr \vu \cdot \mathcal{B} \left[ (T_k'(\vr) \vr - T_k(\vr)) \Div \vu - 
		\avintO{ \Big( (T_k'(\vr) \vr - T_k(\vr)) \Div \vu \Big) } \right] } \right| \br
	&\aleq \| \vr \vu \|_{L^r(\Omega; R^d)} \| \vu \|_{W^{1,q}(\Omega; R^d)} 
	\aleq  \| \vu \|^2_{W^{1,q}(\Omega; R^d)}.
	\label{D102}
\end{align}

Finally, 
\[
\| \vr \vu \|_{L^r(\Omega; R^d)} \| \vu \|_{W^{1,q}(\Omega; R^d)} \aleq 
\| \vr \vu \|_{L^r(\Omega; R^d)}^{q'} + \| \vu \|_{W^{1,q}(\Omega; R^d)}^q,
\]
where, by virtue of \eqref{D103},  
\[
\| \vr \vu \|_{L^r(\Omega; R^d)}^{q'} = 
\| \vr \vu \|_{L^r(\Omega; R^d)}^{q' - q} \| \vr \vu \|_{L^r(\Omega; R^d)}^{q}
\aleq \| \vr \vu \|_{L^r(\Omega; R^d)}^{q' - q} \| \vu \|^q_{W^{1,q}(\Omega; R^d)}
\]
{Note that $q'-q>2$ as $q<2$.}
It remains to check 
\[
r \leq \frac{2 \gamma}{\gamma + 1}, \ \mbox{meaning}\ 
\frac{dq}{(d+1)q - d} \leq \frac{2 \gamma}{\gamma + 1}
\]
in accordance with hypothesis \eqref{i19}. {Finally we can employ \eqref{est2}.}

Applying the same strategy we may estimates the integrals $I_5$ and $I_6$.

\subsubsection{Conclusion}

Summing up the previous estimates and fixing $\ep > 0$ small enough, we arrive at the following conclusion: 
There exists $C > 0$ large enough so that  
\begin{align} 
	\frac{1}{2} \int_0^\infty &\psi \intO{ \Big( p(\vr) - p(\Ov{\vr}) \Big) \Big( T_k(\vr) - T_k (\Ov{\vr}) \Big) } \dt \br
	&\leq C \int_0^\infty \psi \intO{ \mathfrak{E} } \dt 
	+ C  \int_0^\infty \psi \intO{ \Big[ F(\Ds \vu) + F^* (\mathbb{S}) \Big] } \dt \br 
		&\quad -  \int_0^\infty \partial_t \psi \intO{ \vr \vu \cdot \mathcal{B} \left[ \left[ T_k(\vr) - T_k(\Ov{\vr}) - 
		\avintO{ \Big( T_k(\vr) - T_k(\Ov{\vr}) \Big) } \right] \right] } \dt
	\label{D14}
\end{align}	
for any $\psi \in C^1_c(0, \infty)$, $\psi \geq 0$. 

In addition, the kinetic energy integral can be handled in the same way as its 
counterparts in Section \ref{sD1}. Consequently, inequality \eqref{D14} 
gives rise to 
\begin{align}
\int_0^\infty &\psi \intO{ E \left( \vr, \vm \ \Big|\ \Ov{\vr}, 0 \right)} \dt	
\br &\leq C \int_0^\infty \psi \intO{ \mathfrak{E} } \dt 
+ C  \int_0^\infty \psi \intO{ \Big[ F(\Ds \vu) + F^* (\mathbb{S}) \Big] } \dt \br 
&\quad -  \int_0^\infty \partial_t \psi \intO{ \vr \vu \cdot \mathcal{B} \left[ \left[ T_k(\vr) - T_k(\Ov{\vr}) - 
	\avintO{ \Big( T_k(\vr) - T_k(\Ov{\vr}) \Big) } \right] \right] } \dt
	\label{D15}
\end{align}	
for any $\psi \in C^1_c(0, \infty)$, $\psi \geq 0$.

\subsection{Exponential decay} 

Having collected all preliminary estimates we are ready to complete the proof 
of Theorem \ref{iT1}. To begin, exactly as in \cite[Section 5.4]{FeiLuSun} 
we observe that 
\begin{align}
\lambda \left|\intO{ \vr \vu \cdot \mathcal{B} \left[ \left[ T_k(\vr) - T_k(\Ov{\vr}) - 
	\avintO{ \Big( T_k(\vr) - T_k(\Ov{\vr}) \Big) } \right] \right] }
\right|	\leq \intO{ E \left( \vr, \vm \ \Big|\ \Ov{\vr}, 0 \right)} 
\label{D16}	
\end{align}	
provided $\lambda > 0$ is small enough. We introduce a modified relative energy 
\[
\mathcal{F}_\lambda = \intO{ E \left( \vr, \vm \ \Big|\ \Ov{\vr}, 0 \right)}  
- \lambda \intO{ \vr \vu \cdot \mathcal{B} \left[ \left[ T_k(\vr) - T_k(\Ov{\vr}) - 
	\avintO{ \Big( T_k(\vr) - T_k(\Ov{\vr}) \Big) } \right] \right] }.
\]

Summing up the energy inequality \eqref{i13} with \eqref{D15}, \eqref{D16} 
we obtain 
\begin{equation} \label{D17}
\frac{\D }{\dt} \left( \mathcal{F}_\lambda + \intO{ \mathfrak{E} } \right) 
+ \delta 	\left( \mathcal{F}_\lambda + \intO{ \mathfrak{E} } \right) \leq  
C \intO{ \mathfrak{E} } \ \mbox{in}\ \mathcal{D}'(0, \infty)
\end{equation}
for $\delta > 0$ small enough. Consequently, 
\[
\mathcal{F}_\lambda \leq \exp(-\delta t) \left[ \mathcal{F}_\lambda (0) + 
C \int_0^t \exp(\delta s) \left( \intO{ \mathfrak{E}(s) } \right) \right] \D s.
\]

Finally, we apply Corollary \ref{eC1} 
yielding the existence of a dissipative solutions with decreasing defect so that
\[ 
C \int_0^t \exp(\delta s) \left( \intO{ \mathfrak{E}(s) } \right) \D s
\leq 1 \ \mbox{for all}\ t \geq 0.
\]
We have proved Theorem \ref{iT1}.

\section{Concluding remarks}
\label{C}

We have considered the ``isentropic'' pressure--density equation of state 
$p(\vr) = a \vr^\gamma$. The same results remain valid under more general conditions, namely 
\begin{itemize}
\item $p = p(\vr)$ is a strictly increasing and a convex function of the density $\vr$; 
\item the pressure $p(\vr)$ and the pressure potential $P(\vr)$ behave  like
\[
p(\vr) \approx P(\vr) \approx \vr^\gamma \ \mbox{for} \ \vr \to \infty, 
\]	
cf. also the hypotheses of the existence theory in \cite{AbbFeiNov}.
\end{itemize}

As for the potential $F$, we could allow more general shapes as long as 
the structural properties supposed in the present paper are preserved. 
In particular, $F(|Z|) \approx Z^q$ for $|Z| \geq 1$. $F(|Z|) \approx |Z|^2$ for 
$|Z| \leq 1$. 

\section{Acknowledgments}

The work of E.F.~was partially supported by the Czech Sciences Foundation (GA\v CR), Grant Agreement 24--11034S. The Institute of Mathematics of the Czech Academy of Sciences is supported by RVO:67985840. E.F. is a member of the Ne\v cas Center for Mathematical Modelling. A.A. is member of the Italian National Group for the Mathematical Physics (GNFM)  of  INdAM.

The paper was elaborated during the visit of E.F. to Dipartimento di Matematica e Fisica of the University of Campania `` L.Vanvitelli''.

\def\cprime{$'$} \def\ocirc#1{\ifmmode\setbox0=\hbox{$#1$}\dimen0=\ht0
	\advance\dimen0 by1pt\rlap{\hbox to\wd0{\hss\raise\dimen0
			\hbox{\hskip.2em$\scriptscriptstyle\circ$}\hss}}#1\else {\accent"17 #1}\fi}


\begin{thebibliography}{10}
	
	\bibitem{AbbBulKap26}
	A.~Abbatiello, M.~Bul{\' \i}{\v c}ek, and Kaplick{\' y}.
	\newblock On the stability of solutions to non-{N}ewtonian
	{N}avier--{S}tokes--{F}ourier-like systems in the supercritical case.
	\newblock {\em Archive Preprint Series}, {\bf Arxiv Preprint No. 2601.16868},
	2026.
	
	\bibitem{AbbFeiNov}
	A.~Abbatiello, E.~Feireisl, and A.~Novotn\'{y}.
	\newblock Generalized solutions to models of compressible viscous fluids.
	\newblock {\em Discrete Contin. Dyn. Syst.}, {\bf 41}(1):1--28, 2021.
	
	\bibitem{Basa2022}
	D.~Basari{\'c}.
	\newblock Existence of dissipative (and weak) solutions for models of general
	compressible viscous fluids with linear pressure.
	\newblock {\em J. Math. Fluid Mech.}, {\bf 24}(2):22, 2022.
	\newblock Id/No 56.
	
	\bibitem{BOG}
	M.~E. Bogovskii.
	\newblock Solution of some vector analysis problems connected with operators
	div and grad (in {R}ussian).
	\newblock {\em Trudy Sem. S.L. Sobolev}, {\bf 80}(1):5--40, 1980.
	
	\bibitem{BUCLGS}
	T.~Buckmaster, G.~Cao-Labora, and J.~G\'omez-Serrano.
	\newblock Smooth self-similar imploding profiles to 3{D} compressible {E}uler.
	\newblock {\em Quart. Appl. Math.}, {\bf 81}(3):517--532, 2023.
	
	\bibitem{CLGSShiSta}
	G.~Cao-Labora, J.~G\'omez-Serrano, J.~Shi, and G.~Staffilani.
	\newblock Non-radial implosion for compressible {E}uler and {N}avier-{S}tokes
	in {$\Bbb T^3$} and {$\Bbb R^3$}.
	\newblock {\em Camb. J. Math.}, {\bf 13}(4):753--885, 2025.
	
	\bibitem{DiP2}
	R.J. Di{P}erna.
	\newblock Measure-valued solutions to conservation laws.
	\newblock {\em Arch. Rat. Mech. Anal.}, {\bf 88}:223--270, 1985.
	
	\bibitem{DL}
	R.J. DiPerna and P.-L. Lions.
	\newblock Ordinary differential equations, transport theory and {S}obolev
	spaces.
	\newblock {\em Invent. Math.}, {\bf 98}:511--547, 1989.
	
	\bibitem{FanFeiHof}
	F.~Fanelli, E.~Feireisl, and M.~Hofmanov\'{a}.
	\newblock Ergodic theory for energetically open compressible fluid flows.
	\newblock {\em Phys. D}, {\bf 423}:Paper No. 132914, 25, 2021.
	
	\bibitem{EF70}
	E.~Feireisl.
	\newblock {\em Dynamics of viscous compressible fluids}.
	\newblock Oxford University Press, Oxford, 2004.
	
	\bibitem{FeiJuLu}
	E.~Feireisl, A.~J{\"u}ngel, and M.~Luk{\'a}{\v{c}}ov{\'a}-Medvid'ov{\'a}.
	\newblock Maximal dissipation and well-posedness of the {Euler} system of gas
	dynamics.
	\newblock {\em Arch. Ration. Mech. Anal.}, {\bf 250}(4):36, 2026.
	\newblock Id/No 53.
	
	\bibitem{FeiKwoNov}
	E.~Feireisl, Y.-S. Kwon, and A.~Novotn{\'y}.
	\newblock On the long-time behavior of dissipative solutions to models of
	non-{Newtonian} compressible fluids.
	\newblock {\em Arch. Ration. Mech. Anal.}, {\bf 241}(1):475--495, 2021.
	
	\bibitem{FeiLuSun}
	E.~Feireisl, Y.~Lu, and Y.~Sun.
	\newblock Unconditional stability of equilibria in thermally driven
	compressible fluids.
	\newblock {\em Arch. Ration. Mech. Anal.}, {\bf 248}(6):Paper No. 98, 38, 2024.
	
	\bibitem{FeiNovOpen}
	E.~Feireisl and A.~Novotn{\' y}.
	\newblock {\em Mathematics of open fluid systems}.
	\newblock Birkh{\" a}user--Verlag, Basel, 2022.
	
	\bibitem{GAL}
	G.~P. Galdi.
	\newblock {\em An introduction to the mathematical theory of the {N}avier -
		{S}tokes equations, I.}
	\newblock Springer-Verlag, New York, 1994.
	
	\bibitem{GEHEHI}
	M.~Gei{\ss}ert, H.~Heck, and M.~Hieber.
	\newblock On the equation {${\rm div}\,u=g$} and {B}ogovski\u\i's operator in
	{S}obolev spaces of negative order.
	\newblock In {\em Partial differential equations and functional analysis},
	volume 168 of {\em Oper. Theory Adv. Appl.}, pages 113--121. Birkh\"auser,
	Basel, 2006.
	
	\bibitem{LI4}
	P.-L. Lions.
	\newblock {\em Mathematical topics in fluid dynamics, Vol.2, Compressible
		models}.
	\newblock Oxford Science Publication, Oxford, 1998.
	
	\bibitem{MAM1}
	A.~E. Mamontov.
	\newblock Global solvability of the multidimensional {N}avier- {S}tokes
	equations of a compressible fluid with nonlinear viscosity, {I}.
	\newblock {\em Siberian Math. J.}, {\bf 40}(2):351--362, 1999.
	
	\bibitem{MAM2}
	A.~E. Mamontov.
	\newblock Global solvability of the multidimensional {N}avier- {S}tokes
	equations of a compressible fluid with nonlinear viscosity, {I}{I}.
	\newblock {\em Siberian Math. J.}, {\bf 40}(3):541--555, 1999.
	
	\bibitem{MeRaRoSz}
	F.~Merle, P.~Rapha\"{e}l, I.~Rodnianski, and J.~Szeftel.
	\newblock On the implosion of a compressible fluid {I}: smooth self-similar
	inviscid profiles.
	\newblock {\em Ann. of Math. (2)}, {\bf 196}(2):567--778, 2022.
	
	\bibitem{MeRaRoSzbis}
	F.~Merle, P.~Rapha\"{e}l, I.~Rodnianski, and J.~Szeftel.
	\newblock On the implosion of a compressible fluid {II}: singularity formation.
	\newblock {\em Ann. of Math. (2)}, {\bf 196}(2):779--889, 2022.
	
	\bibitem{PengShiWu}
	Y.-F. Peng, X.~Shi, and Y.~Wu.
	\newblock Exponential decay for {Lions}-{Feireisl}'s weak solutions to the
	barotropic compressible {Navier}-{Stokes} equations in {3D} bounded domains.
	\newblock {\em Indiana Univ. Math. J.}, {\bf 70}(5):1813--1831, 2021.
	
\end{thebibliography}

\end{document}